\documentclass[12pt,reqno]{amsart}
\usepackage[paperwidth=8.5in, twoside=false, top=1.35in, bottom=1.03in,
right=1.03in, left=1.05in]{geometry}%
\usepackage[T1]{fontenc}
\usepackage{lmodern}
\usepackage{microtype}
\usepackage{amsmath,amssymb,amsthm,mathtools}
\usepackage{mathrsfs}
\usepackage{enumitem}
\usepackage{float}
\usepackage{placeins}
\usepackage{graphicx}
\usepackage{xcolor}
\usepackage{hyperref}

\allowdisplaybreaks
\numberwithin{equation}{section}

\newtheorem{theorem}{Theorem}[section]
\newtheorem{proposition}[theorem]{Proposition}
\newtheorem{lemma}[theorem]{Lemma}
\newtheorem{corollary}[theorem]{Corollary}
\newtheorem{remark}[theorem]{Remark}

\newcommand{\C}{\mathbb C}
\newcommand{\R}{\mathbb R}
\newcommand{\D}{\mathbb D}
\newcommand{\E}{\mathbb E}
\newcommand{\1}{\mathbf 1}
\newcommand{\dd}{\,\mathrm d}
\newcommand{\supp}{\operatorname{supp}}
\newcommand{\dist}{\operatorname{dist}}
\newcommand{\Rea}{\operatorname{Re}}
\newcommand{\Ima}{\operatorname{Im}}
\newcommand{\push}{_{\#}}
\newcommand{\wto}{\xrightarrow{\mathrm w}}
\newcommand{\sclaw}{\mathsf{sc}}

\title[Deterministic elliptic universality for polynomial heat flow]
{Deterministic elliptic universality for polynomial heat flow}

\author{Truong Vu$^*$}
\address{$^*$ University of California Los Angeles, CA, USA.}

\email{ truongvu@math.ucla.edu
}
\date{September 2026}

\begin{document}

\begin{abstract}
In this paper, we prove a deterministic universality theorem for polynomial heat flow
with the initial zeros lying in an elliptic.  Let $p_N$ be monic of degree $N$, with its empirical
measure of zeros converging weakly to $\mu_{S,c_0}$, where $|c_0|<S$, and set
$q_{N,c}=\exp(-(c-c_0)\partial_z^2/(2N))p_N$.
For $|c|<S$, the empirical measure of zeros of $q_{N,c}$ converges to $\mu_{S,c}$, uniformly on
compact parameter sets, without any moment or size condition on exceptional
roots.  After a scalar normalization, the logarithmic potentials converge
locally in $W^{1,p}$ for $1\le p<2$. At and beyond $|c|=S$, the limiting law is the rotated semicircle law
of variance $|c|$, and the average Green function of its supporting segment
tends to zero.  The logarithmic-tail condition is necessary and sufficient
for unnormalized potential convergence at the initial parameter. The proof extends Assiotis's shifted Gaussian norm-transfer method to
arbitrary deterministic zero arrays.  A scaled Laplace principle
identifies the initial norm rates under weak convergence only, and
Gaussian integral asymptotics determine the full limiting zero measure
without prior tightness. A self-contained Hermite-extremal criterion and a moving-variance
argument give uniformity through the collapse boundary.
\end{abstract}

\maketitle

\section{Introduction}

Let $p$ be a polynomial of degree $N$ and $t$ in $\mathbb{C}$, we define 
\begin{equation}\label{eq:heat-def}
 \mathcal H_{N,t}p
 :=\exp\!\left(-\frac{t}{2N}\partial_z^2\right)p
 =\sum_{k=0}^{\lfloor N/2\rfloor}
   \frac1{k!}\left(-\frac{t}{2N}\right)^k\partial_z^{2k}p.
\end{equation}
For $p$ is not constant with degree $\deg p$ and $\zeta_1, \ldots, \zeta_{\deg p}$ are its roots (counted with multiplicity),
its empirical zero measure is defined by
\[
 \nu_p:=\frac{1}{\deg p}\sum_{j=1}^{\deg p}\delta_{\zeta_j}.
\]
 The basic problem is to
determine $\nu_{\mathcal H_{N,t}p_N}$ from the limiting measure of $\nu_{p_N}$.
For a finite positive Borel measure $\rho$ on $\mathbb{C}$ satisfying
$\int\limits\log(1+|w|)\dd\rho(w)<\infty$, we write
\begin{equation}\label{eq:potential-cauchy}
 U_\rho(z)=\int_{\mathbb{C}}\log|z-w|\dd\rho(w),\qquad
 G_\rho(z)=\int_{\mathbb{C}}\frac{\dd\rho(w)}{z-w}.
\end{equation}
The logarithmic potential is understood as an $L^1_{\mathrm{loc}}$ function,
with possible value $-\infty$ on an exceptional set.  The Cauchy transform is
a locally $L^p$ function for $1\le p<2$.

The backward heat flow on polynomials with real roots was studied extensively before
the corresponding problem with complex roots.  Voit and Woerner
\cite{VoitWoerner2022} first obtained convergence to free convolution with
the semicircle law through the deterministic type-$A$ particle dynamics.
Kabluchko~\cite{Kabluchko2025} later gave an explicit treatment of
the backward heat flow for polynomials with real roots. With our sign
convention, the real-rooted results cited above identify the limiting
zero distribution at positive real times. Under their respective
hypotheses, an initial law $\rho$ evolves at time $t>0$ to
$\rho\boxplus\mathsf{sc}_t$, the free additive convolution of $\rho$ with
the centered semicircle law of variance $t$ (see \cite{Biane1997}).

For polynomials with complex roots, Hall and Ho proposed a conjecture
on random-matrix deformations and a corresponding conjecture on the
heat flow of characteristic polynomials
\cite[Conjectures~2.1 and~2.3]{HallHo2025}. They also formulated a
conjecture for general polynomial sequences whose limiting zero
distribution has a globally Lipschitz Cauchy transform
\cite[Conjecture~1.4]{HallHo2025}. In this formulation, the circular
law can serve as the initial zero distribution even for deterministic
polynomials. Starting from the circular law, the proposed transport
gives uniform measure on an ellipse. As the minor axis shrinks to
zero, these elliptic laws converge to a semicircle law on the
limiting segment.  The transport and PDE
assertions in that conjecture are formulated for sufficiently small times.
Their heat operator is $\exp(\tau\partial_z^2/(2N))$ where
$\tau=-(c-c_0)$.
The Cauchy transform of a nondegenerate elliptic law is globally
Lipschitz. Indeed, the two expressions in
\eqref{eq:explicit-elliptic-cauchy} agree on the boundary of the
ellipse and have bounded derivatives on their respective sides.
For these laws we give a direct proof of convergence of the zero
measures throughout $|c|<S$ and, under \eqref{eq:log-tight}, also
for $|c|\ge S$. The Conjecture~1.4 in \cite{HallHo2025} for general initial measures remains open. It is also interesting to see whether we can
remove the tail hypothesis from boundary zero-measure convergence.

In a recent joint work, Hall and the author
\cite[Theorems~1.5 and~1.12]{HallVu2026} prove the additive heat
flow conjecture of Hall and Ho for compactly supported initial
measures with globally Lipschitz Cauchy transforms. Their all-time
universality theorem, combined with the explicit limits obtained
here, removes the tail condition from the convergence of the zero
measures for $|c|\ge S$ (see Remark~\ref{rem:tails}).

The elliptic and semicircle laws also arise as spectral limits of Gaussian
random matrices; see \cite{Forrester2010}.  Initial root geometry remains
substantive: high powers of a fixed complex-rooted polynomial can instead
have a curve-supported evolution \cite{HofertJalowyKabluchko2026}.

\subsection{Elliptic and semicircle laws}

Denote $\mathbb{D}=\{u\in\mathbb{C}:|u|<1\}$.  For $S>0$ and $c\in\mathbb{C}$ with $|c|<S$, set
\begin{equation}\label{eq:ellipse}
 E_{S,c}=\left\{\sqrt S\,u+\frac{c}{\sqrt S}\,\overline u:
                     |u|\le1\right\}.
\end{equation}
The elliptic law $\mu_{S,c}$ is normalized area measure on $E_{S,c}$
\begin{equation}\label{eq:ellipse-measure}
 \dd\mu_{S,c}(z)=\frac{S}{\pi(S^2-|c|^2)}\1_{E_{S,c}}(z)\dd A(z).
\end{equation}
Write $U_{S,c}=U_{\mu_{S,c}}$.
If $c=|c|e^{2i\theta}$, the ellipse has semiaxes
$\sqrt S\pm |c|/\sqrt S$ and is rotated through angle $\theta$.

For $R>0$, let $\mathsf{sc}_R$ be the centered semicircle law of variance $R$,
\begin{equation}\label{eq:semicircle}
 d\sclaw_R(x)=\frac{\sqrt{4R-x^2}}{2\pi R}
              \1_{[-2\sqrt R,2\sqrt R]}(x)\, d x.
\end{equation}
For $c=Re^{2i\theta}\ne 0$, we write
\begin{equation}\label{eq:rot-sc}
 \mathsf{sc}_c:=(x\mapsto e^{i\theta}x)\push\mathsf{sc}_R.
\end{equation}
This is well defined because $\mathsf{sc}_R$ is invariant under $x\mapsto-x$.
Let $\alpha_R$ denote the arcsine probability measure on
$[-2\sqrt R,2\sqrt R]$.  For $c=Re^{2i\theta}\ne 0$, let $\alpha_c$ be its
rotation by $e^{i\theta}$ and put
\begin{equation}\label{eq:rot-green}
 g_c(z)=U_{\alpha_c}(z)-\frac{1}{2}\log R.
\end{equation}
This is the Green function of the complement of the rotated segment, with pole
at infinity.

It is convenient to combine the two phases into the probability measure
\begin{equation}\label{eq:phase-law}
 \Lambda_{S,c}=
 \begin{cases}
  \mu_{S,c},& |c|<S,\\
  \mathsf{sc}_c,& |c|\ge S.
 \end{cases}
\end{equation}
The map $c\mapsto\Lambda_{S,c}$ is weakly continuous.  Indeed, for
$|c|\le S$ it is the pushforward of normalized area measure on the unit disk
under $u\mapsto\sqrt S\,u+c\overline u/\sqrt S$.  When $|c|=S$, this
pushforward is exactly $\mathsf{sc}_c$, so the two branches agree at the boundary.

\subsection{Main theorem}
A sequence of probability measures $(\rho_N)_{N\ge 1}$ is called
 \textit{logarithmically tight }
if
\begin{equation}\label{eq:log-tight}
 \lim_{R\to\infty}\limsup_{N\to\infty}
 \int_{|z|>R}\log(1+|z|)\dd\rho_N(z)=0.
\end{equation}
This is uniform integrability of the logarithmic moment. 
We write $d_{\mathrm{BL}}$ for the bounded--Lipschitz metric on probability
measures on $\mathbb{C}$.

\begin{theorem}
\label{thm:main}
Fix $S>0$ and $c_0\in\mathbb{C}$ with $|c_0|<S$.  Let $p_N$ be monic polynomials of
degree $N$ and assume only that
\begin{equation}\label{eq:initial-conv}
 \nu_{p_N}\wto\mu_{S,c_0}.
\end{equation}
For $c\in\mathbb{C}$, define
\begin{equation}\label{eq:qnc}
 q_{N,c}(z)=\exp\!\left(-\frac{c-c_0}{2N}\partial_z^2\right)p_N(z).
\end{equation}
Let $\lambda_{N,1},\ldots,\lambda_{N,N}$ be the zeros of $p_N$.  Choose
$R_0>1$ so that $E_{S,c_0}\subset D(0,R_0)$, and set
\begin{equation}\label{eq:main-projective-normalization}
 A_N=\prod_{|\lambda_{N,j}|>R_0}(1+|\lambda_{N,j}|),\qquad
 \widehat q_{N,c}=A_N^{-1}q_{N,c}.
\end{equation}
Then the following hold.
\begin{enumerate}[label=\textnormal{(\roman*)}]
\item For every compact set $K\subset\{c:|c|<S\}$ and every compact set
$B\subset\mathbb{C}$,
\begin{equation}\label{eq:uniform-planar}
 \sup_{c\in K}\left[
 d_{\mathrm{BL}}\bigl(\nu_{q_{N,c}},\mu_{S,c}\bigr)
 +\left\|\frac1N\log|\widehat q_{N,c}|-U_{S,c}\right\|_{L^1(B)}
 \right]
 \longrightarrow0.
\end{equation}
Moreover, for every $1\le p<2$,
\begin{equation}\label{eq:uniform-planar-cauchy}
 \sup_{c\in K}
 \left\|\frac{q_{N,c}'}{Nq_{N,c}}-G_{\mu_{S,c}}\right\|_{L^p(B)}
 \longrightarrow0.
\end{equation}
\item If $(\nu_{p_N})$ is logarithmically tight, then for all compact sets
$K, B\subset\mathbb{C}$,
\begin{equation}\label{eq:phase-diagram}
 \sup_{c\in K}\left[
 d_{\mathrm{BL}}\bigl(\nu_{q_{N,c}},\Lambda_{S,c}\bigr)
 +\left\|\frac1N\log|q_{N,c}|-U_{\Lambda_{S,c}}\right\|_{L^1(B)}
 \right]\longrightarrow0,
\end{equation}
and, for every $1\le p<2$,
\begin{equation}\label{eq:phase-diagram-cauchy}
 \sup_{c\in K}
 \left\|\frac{q_{N,c}'}{Nq_{N,c}}-G_{\Lambda_{S,c}}\right\|_{L^p(B)}
 \longrightarrow 0.
\end{equation}
In addition, for all compact set $K_+\subset\{c:|c|\ge S\}$, we have
\begin{equation}\label{eq:uniform-green-collapse}
 \sup_{c\in K_+}\int_{\mathbb{C}} g_c(z)\dd\nu_{q_{N,c}}(z)\longrightarrow 0.
\end{equation}
\end{enumerate}
\end{theorem}

Some previous works studied several special cases of the elliptic: circular-to-elliptic limits for independent-coefficient random
polynomials in \cite{HHJK2025}, elliptic-to-elliptic limits for characteristic polynomials of Gaussian matrices in \cite{Assiotis2026}, and heat-flow
limits for i.i.d.\ roots in \cite{Jalowy2026}, which in particular apply to
elliptic case for sufficiently small positive heat times.  Theorem~\ref{thm:main}
treats arbitrary deterministic arrays satisfying weak convergence to the
elliptic law, and gives the stated uniformity in the heat parameter and the
potential and Cauchy-transform conclusions.

The proof follows Assiotis's strategy of transferring shifted Gaussian
norms and recovering the limiting zero measure from their exponential
rates.  The exact transfer identity, planar contact argument, and boundary
positive-perturbation method originate in \cite{Assiotis2026}.  For general
deterministic arrays, weak convergence allows a vanishing proportion of
arbitrarily distant roots, which can change monic norm rates.  The scalar
normalization in \eqref{eq:main-projective-normalization} removes this
defect.  The scaled Laplace principle and the measure-recovery argument
then identify the planar limit without prior tightness of the evolved
zeros.  A moving-variance argument gives uniformity through collapse under
logarithmic uniform integrability.

Multiplying $p_N$ by $A_N^{-1}$ preserves its zeros and their
multiplicities. By linearity of the heat operator, the evolution of
$A_N^{-1}p_N$ is $A_N^{-1}q_{N,c}$. The term ``scaled Laplace
principle'' refers to this normalization of the polynomial. The
factor $1/N$ in \eqref{eq:heat-def} sets the time scale of the flow.

The limiting Cauchy transforms have explicit formulas. Suppose first
that $|c|<S$. For $z$ outside the ellipse $E_{S,c}$, let $W$ be the
unique solution of
\[
 z=\sqrt S\,W+\frac{c}{\sqrt S\,W}
\]
with $|W|>1$. Then
\begin{equation}\label{eq:explicit-elliptic-cauchy}
 G_{\mu_{S,c}}(z)=
 \begin{cases}
 \dfrac{S\overline z-\overline c\,z}{S^2-|c|^2},
     & z\in E_{S,c},\\[6pt]
 \dfrac{1}{\sqrt S\,W},
     & z\notin E_{S,c}.
 \end{cases}
\end{equation}
For the rotated semicircle law $\mathsf{sc}_c$, with $c\ne0$, we have
\begin{equation}\label{eq:explicit-semicircle-cauchy}
 G_{\mathsf{sc}_c}(z)=\frac{z-\sqrt{z^2-4c}}{2c},
 \qquad z\notin\supp\mathsf{sc}_c,
\end{equation}
where the square root is chosen so that $\sqrt{z^2-4c}/z\to1$ as
$|z|\to\infty$. The supporting segment has planar area zero, so
\eqref{eq:explicit-semicircle-cauchy} determines the Cauchy transform
almost everywhere, as required for the $L^p$ convergence in
\eqref{eq:phase-diagram-cauchy}.

Since $(\partial_x-i\partial_y)U_\rho=G_\rho$ in the sense of
distributions, the convergence of the potentials and their Cauchy
transforms gives the following Sobolev convergence result.

\begin{corollary}
\label{cor:sobolev-potentials}
Let $B\Subset\C$ be a bounded Lipschitz domain and $1\le p<2$.
Under the assumptions of Theorem~\ref{thm:main}(i),
\begin{equation}\label{eq:planar-sobolev}
 \sup_{c\in K}
 \left\|\frac1N\log|\widehat q_{N,c}|-U_{S,c}
 \right\|_{W^{1,p}(B)}\longrightarrow 0 \quad \text{as}\quad N\to \infty
\end{equation}
for every compact $K\subset\{|c|<S\}$.  Under the logarithmic-tightness
assumption of Theorem~\ref{thm:main}(ii),
\begin{equation}\label{eq:phase-sobolev}
 \sup_{c\in K}
 \left\|\frac1N\log|q_{N,c}|-U_{\Lambda_{S,c}}
 \right\|_{W^{1,p}(B)}\longrightarrow 0 \quad \text{as}\quad N\to \infty
\end{equation}
for every compact $K\subset \mathbb{C}$.
\end{corollary}

The logarithmic
hypothesis removes the scalar defect and permits parameter sequences to
approach $|c|=S$ from either side.  The Green-function conclusion confines all
but a vanishing proportion of the zeros to neighborhoods of the limiting
segment while controlling logarithmic escape.  It does not assert eventual
real-rootedness, Hausdorff convergence of the entire zero set, or control of
every individual zero.

This last assertion has the following concrete form.  For $c=R e^{2i\theta}$, we write
\begin{equation}\label{eq:rotated-segment}
 I_c=e^{i\theta}[-2\sqrt R,2\sqrt R]=\supp\mathsf{sc}_c.
\end{equation}

\begin{corollary}
\label{cor:uniform-confinement}
Under the assumptions of Theorem~\ref{thm:main}(ii), let
$K_+\subset\{c:|c|\ge S\}$ be a compact set.  For every $\delta>0$,
\begin{equation}\label{eq:uniform-tube-confinement}
 \sup_{c\in K_+}\nu_{q_{N,c}}
 \bigl(\{z:\dist(z,I_c)\ge\delta\}\bigr)\longrightarrow0.
\end{equation}
Moreover, there exists $M_0=M_0(K_+)$ such that, for every $M\ge M_0$,
\begin{equation}\label{eq:uniform-output-log-tail}
 \sup_{c\in K_+}\int_{|z|>M}\log(1+|z|)
 \dd\nu_{q_{N,c}}(z)\longrightarrow0.
\end{equation}
\end{corollary}

\begin{corollary}
\label{cor:circular}
Suppose that $\nu_{p_N}\wto\mu_{1,0}$ as $N$ goes to infinity, the uniform law on the unit disk.
Then the zero measures of $\exp(-t\partial_z^2/(2N))p_N$ converge to
$\mu_{1,t}$, uniformly for $t$ in compact subsets of $\{|t|<1\}$.  If the
initial zero measures are logarithmically tight, then the full
circular--elliptic--semicircular phase diagram converges uniformly on every
compact subset of the $t$-plane, in the sense of Theorem~\ref{thm:main}(ii).
\end{corollary}

\begin{corollary}
\label{cor:outliers} Fix $S>0$ and $c_0\in\mathbb{C}$ with $|c_0|<S$. 
Let $k_N=o(N)$, and let $r_N$ be monic of degree $N-k_N$. Assume that the zeros of $r_N$ lie in a common compact subset of $\mathbb{C}$ and that
$ \nu_{r_N}\wto\mu_{S,c_0}$ as $N$ goes to infinity.

For arbitray complex numbers $\eta_{N,1},\ldots,\eta_{N,k_N}$, set
\[
 p_N(z)=r_N(z)\prod_{j=1}^{k_N}(z-\eta_{N,j})
\]
and define $q_{N,c}$ as in \eqref{eq:qnc}. 
Then the convergence in \eqref{eq:uniform-planar} holds, with no restriction on the locations of the outliers $\eta_{N,j}$.  If, in addition,
\begin{equation}\label{eq:outlier-condition}
 \frac1N\sum_{j=1}^{k_N}\log(1+|\eta_{N,j}|)\longrightarrow0\quad \text{as}\quad N\to \infty,
\end{equation}
then all conclusions of Theorem~\ref{thm:main}(ii) hold. 

Under the above assumptions, condition \eqref{eq:outlier-condition} is also necessary and sufficient for

\begin{equation}
    \frac{1}{N}\log|p_N|\longrightarrow U_{S,c_0}\quad \text{as}\quad N\to \infty\qquad  \text{in } L^1_{\mathrm{loc}}(\mathbb{C}).
\end{equation}
\end{corollary}
\begin{remark}
    The planar convergence in \eqref{eq:uniform-planar} is preserved after adding a vanishing proportion of zeros at arbitrary locations. For a fixed number of outliers, condition \eqref{eq:outlier-condition} holds whenever each outlier grows subexponentially in $N$.
\end{remark}

We also obtain almost-sure limits for random roots and completely explicit
deterministic examples.

\begin{corollary}[Almost-sure limits for i.i.d.\ roots]
\label{cor:iid}
Fix $S>0$ and $c_0\in \mathbb{C}$ with $|c_0|<S$. Let $(X_j)_{j\ge 1}$ be i.i.d. complex-valued random variales with common law $\mu_{S,c_0}$ and define
$p_N(z)=\prod_{j=1}^N(z-X_j)$.  Then, almost surely, all conclusions of
Theorem~\ref{thm:main}(ii) hold. In particular, the convergence in \eqref{eq:phase-diagram}--\eqref{eq:phase-diagram-cauchy} hold locally uniformly in $c\in \mathbb{C}.$
\end{corollary}

Galligo, Najnudel and Vu \cite{GalligoNajnudelVu2025} and
Najnudel and Vu \cite{NajnudelVu2026} studied equally spaced points
on concentric circles in connection with repeated differentiation
of polynomials. In the next example we rotate the points on each
circle by an angle that depends on its radius and then apply a
real-linear map from the disk to the ellipse.

\begin{figure}[H]
 \centering
 \includegraphics[width=\textwidth]{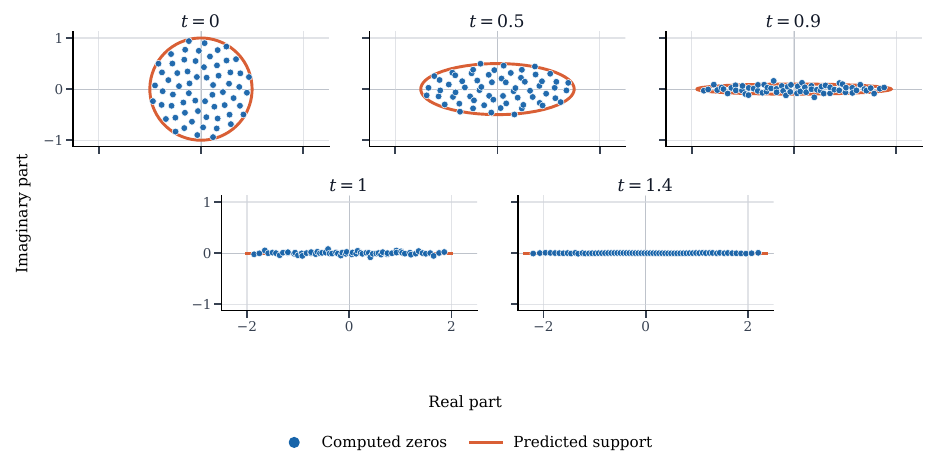}
 \caption{Zeros of $\mathcal H_{64,t}p_{64}$ for the disk array
 of Corollary~\ref{cor:explicit}, with $S=1$ and $c_0=0$.
 The panels show $t=0,\,0.5,\,0.9,\,1,$ and $1.4$.
 For $t<1$, the curve is the boundary of the limiting ellipse
 $E_{1,t}$. For $t\ge1$, the line segment
 $[-2\sqrt t,2\sqrt t]$ is the support of the limiting
 semicircle law.}
 \label{fig:phase-transition}
\end{figure}

\begin{corollary}
\label{cor:explicit}
For $m\ge1$, put $N=m^2$ and
$$
 u_{j,k}^{(m)}=\sqrt{\frac{j-\tfrac12}{m}}
       \exp\!\left(\frac{2\pi i(k+j\sqrt2)}m\right),\qquad
 1\le j,k\le m,
$$
and
$$
 \lambda_{j,k}^{(m)}=\sqrt S\,u_{j,k}^{(m)}
       +\frac{c_0}{\sqrt S}\overline{u_{j,k}^{(m)}}.
$$
If $p_{m^2}(z)=\prod_{j,k=1}^m(z-\lambda_{j,k}^{(m)})$, then the conclusion of
Theorem~\ref{thm:main} holds along $N=m^2$.
\end{corollary}
Figure~\ref{fig:phase-transition} illustrates the transition in
Theorem~\ref{thm:main} for the deterministic array of
Corollary~\ref{cor:explicit}.

The circular i.i.d.-root problem was proposed in
\cite[Conjecture~2.14(a)]{HHJK2025} and is also addressed by Jalowy
\cite{Jalowy2026}.  Corollary~\ref{cor:iid} follows here from the
deterministic theorem on the probability-one event of initial empirical
weak convergence; compact support supplies logarithmic uniform
integrability.  Theorem~\ref{thm:main} also applies to deterministic arrays
without any assumption of local randomness or irregularity.

The elliptic hypothesis is nevertheless substantive.  Weak
convergence alone cannot determine heat-flow evolution for an arbitrary
initial measure: the evenly spaced roots of $z^N-r^N$ and suitably scaled
Kac polynomials have the same limiting circle law but can have different
heat-evolved limiting measures \cite[Example~2.3 and Proposition~4.4]{HHJK2025}.

\subsection{Proof architecture}
The proof of Theorem~\ref{thm:main} is based on identifying the limiting empirical zero measure from the logarithmic asymptotics of Gaussian $L^2$ norms. An exact identity relateds these norms before and after applying the heat operator. 

For $v>|c|$ and $a\in \mathbb{C}$, let $\gamma_{N;v,c,a}$ denote the law of a complex Gaussian random variable $Z$ with 
\[
\mathbb{E}Z=1,\qquad \mathbb{E}|Z-a|^2=\frac{v}{N},\qquad \mathbb{E}(Z-a)^2=\frac{c}{N}. 
\]
For every polynomial $p$ and $v>\max\{|c_0|,|c_1|\}$, Assiotis's identity [\cite{Assiotis2026}, Proposition~2.1] gives
\begin{equation}
        \int_{\mathbb C}
    \left|
        e^{-(c_1-c_0)\partial_z^2/(2N)}p(z)
    \right|^2\,d\gamma_{N;v,c_1,a}(z)
    =
    \int_{\mathbb C}|p(z)|^2\,
    d\gamma_{N;v,c_0,a}(z).
\end{equation}
Thus the Gaussian norms of the evolved polynomial can be computed from those of the initial polynomial. We recall a short proof of this identity in Section~2.

The next step is to determine the asymptotic behavior of the initial norms. In Section~3, we prove a Laplace principle under weak convergence of the empirical measures. Suppose that these measures converge to a compactly supported probability measure with continuous logarithmic potential $U$. After a suitable scalar normalization $\widehat p_N$, 
\begin{equation}
    \frac{1}{N}\log\int_{\mathbb{C}}|\widehat{p}_N(z)|^2e^{-NQ(z)}\,dA(z)\longrightarrow \sup_{z\in\mathbb{C}}\{2U(z)-Q(z)\} \quad \text{as}\quad N\to \infty
\end{equation}
for every real quadratic polynomial $Q$ with positive definite quadratic part. The normalization accounts for zeros escaping to infinity and leaves the empirical zero measure unchanged. This allows us to obtain the norm asymptotics without imposing a logarithmic moment condition. The proof combines local $L^1$ convergence of the normalized logarithms with a global growth bound that controls the Gaussian tails.

For elliptic initial laws, the variational quantities appearing in this Lapplace principle can be computed explicitly. For the family of shifted Gaussian weights used in the proof, their values are independent of the elliptic parameter. The Gaussian norm identity therefore gives the evolved polynomials the same limiting logarithmic norms as those associated with the proposed limiting elliptic law. 

To deduce convergence of the empirical zero measures from these asymptotics, we use the characterization of the elliptic potential by a quadratic upper bound. For $|c|<S$, 
\begin{equation}
    U_{S,c}(z)\le \frac{1}{2} Q_{S,c,0}(z)+\frac{1}{2}(\log S-1),
\end{equation}
with equality precisely on $E_{S,c}$. An evaluation bound derived from Mehler's formula gives the same upper bound, up to an error tending to zero, for the normalized logarithms of the evolved polynomials. By varying the mean of the Gaussian weight, we obtain variational problems whose unique maximizers range over the interior of the ellipse. The norm asymptotics then force every subsequential limit of the normalized logarithms to agree with $U_{S,c}$ there. Since the interior of the ellipse has full $\mu_{S,c}$-measure, this identifies the limiting impirical zero measure and yields convergence of the normalized logarithmic potentials in $L^1_{\mathrm{loc}}(\mathbb{C})$. Tightness follows from the same argument. The identification also applies to the nonmonic polynomials produced by scalar normalization. Applying it along convergent parameter sequences gives uniform convergence on compact subsets of $\{|c|<S\}$.

The boundary $|c|=S$ requires a separate argument, since the Gaussian law with $v=S$ becomes degenerate. After a rotation, the problem reduces to an asymptotic statement about $L^2$ norms under a real Gaussian law. Section~6 establishes a criterion based on the extremal property of Hermite polynomials. Mehler's formula gives tightness and concentration near the limiting segment. Perturbations of the arcsine law with Chebyshev polynomial identities then identify every subsequential limit as the semicircle law.

Under the logarithmic tightness assumption, the scalar normalization satisfies $\log A_N=o(N)$, and the required norm asymptotics hold for the original monic polynomials. Section~7 extends the Hermite criterion to varying parameters by rotation and rescaling to a fixed variance. For $|c|>S$, comparison with the potentials of larger confocal ellipses supplies the required norm asymptotics. Together, these arguments prove convergence uniformly on compact subsets of the parameter plane, including sequences approaching $|c|=S$ from either side.
%%%%%%55

\section{Exact Gaussian norm transfer}
\label{sec:transfer}

For $v>|c|$ and $a\in\mathbb{C}$, we define
\begin{equation}\label{eq:Q}
 Q_{v,c,a}(z)=
 \frac{v|z-a|^2-\Rea\!\big(\overline c(z-a)^2\big)}{v^2-|c|^2}
\end{equation}
and
\begin{equation}\label{eq:gamma}
 \dd\gamma_{N;v,c,a}(z)
 =\frac{N}{\pi\sqrt{v^2-|c|^2}}
   e^{-NQ_{v,c,a}(z)}\dd A(z).
\end{equation}
If $Z\sim\gamma_{N;v,c,a}$ and $W=Z-a$, then
\begin{equation}\label{eq:gauss-moments}
 \E W^2=\frac cN,\qquad \E|W|^2=\frac vN.
\end{equation}

We introduce the monic heat polynomials
\begin{equation}\label{eq:heat-polys}
 h_{k,c,N}(z)=\exp\!\left(-\frac{c}{2N}\partial_z^2\right)z^k.
\end{equation}
For real $R>0$, their relation to the probabilists' Hermite polynomials is
\begin{equation}\label{eq:hermite-normalization}
 h_{k,R,N}(x)=\left(\frac RN\right)^{k/2}
 \operatorname{He}_k\!\left(\sqrt{\frac NR}\,x\right),
\end{equation}
where $\sum_{k\ge0}\operatorname{He}_k(x)u^k/k!=e^{xu-u^2/2}$.
Their exponential generating function is
\begin{equation}\label{eq:heat-egf}
 \sum_{k=0}^\infty h_{k,c,N}(z-a)\frac{u^k}{k!}
 =\exp\!\left(u(z-a)-\frac{cu^2}{2N}\right).
\end{equation}

\begin{lemma}[Gaussian orthogonality]
\label{lem:orthog}
For $k,\ell\ge0$,
\begin{equation}\label{eq:orthog}
 \int_{\C}h_{k,c,N}(z-a)\overline{h_{\ell,c,N}(z-a)}
       \dd\gamma_{N;v,c,a}(z)
 =\delta_{k\ell}k!\left(\frac vN\right)^k.
\end{equation}
\end{lemma}

\begin{proof}
For formal variables $u,w$, \eqref{eq:gauss-moments} gives
\[
 \E e^{uW+w\overline W}
 =\exp\!\left(\frac{cu^2+2vuw+\overline c\,w^2}{2N}\right).
\]
Multiply \eqref{eq:heat-egf} by its conjugate counterpart, integrate, and
compare coefficients of $u^kw^\ell$.
\end{proof}

The following shifted Gaussian norm-transfer identity is due to Assiotis
\cite[Proposition~2.1]{Assiotis2026}.  We include its proof in the present
normalization.

\begin{proposition}[Exact shifted norm transfer {\cite[Proposition~2.1]{Assiotis2026}}]
\label{prop:transfer}
Let $c_0,c_1\in\C$, $v>\max(|c_0|,|c_1|)$, and $a\in\C$.  For every polynomial
$p$, put $q=e^{-(c_1-c_0)\partial_z^2/(2N)}p$.  Then
\begin{equation}\label{eq:transfer}
 \int_{\C}|q|^2\dd\gamma_{N;v,c_1,a}
 =\int_{\C}|p|^2\dd\gamma_{N;v,c_0,a}.
\end{equation}
\end{proposition}

\begin{proof}
Expand $p$ in the basis
$\{h_{k,c_0,N}(z-a)\}_{k\ge0}$.  The heat operator maps this basis termwise to
$\{h_{k,c_1,N}(z-a)\}_{k\ge0}$.  The squared norms in
Lemma~\ref{lem:orthog} depend on $v$ but not on $c$, proving the identity.
\end{proof}

We also need its degenerate real-line limit.  For $a\in\mathbb{R}$, let
\begin{equation}\label{eq:real-gauss}
 \dd\gamma^{\R}_{N;R,a}(x)
 =\sqrt{\frac{N}{2\pi R}}
  \exp\!\left(-\frac{N(x-a)^2}{2R}\right)\dd x.
\end{equation}

\begin{corollary}
\label{cor:deg-transfer}
Let $R>0$, $|c_0|<R$, $a\in\mathbb{R}$, and
$q=e^{-(R-c_0)\partial_z^2/(2N)}p$.  Then
\begin{equation}\label{eq:deg-transfer}
 \int\limits_{\R}|q(x)|^2\dd\gamma^{\mathbb{R}}_{N;R,a}(x)
 =\int\limits_{\mathbb{C}}|p(z)|^2\dd\gamma_{N;R,c_0,a}(z).
\end{equation}
\end{corollary}

\begin{proof}
Apply Proposition~\ref{prop:transfer} with target covariance $c_1=R$ and mixed
variance $v>R$, then let $v\downarrow R$.  The target Gaussian converges to
\eqref{eq:real-gauss}, the initial Gaussian converges to
$\gamma_{N;R,c_0,a}$, and polynomial moments converge.
\end{proof}

\section{Logarithmic Laplace principles}
\label{sec:laplace}

Recall the logarithmic potential and Cauchy transform from
\eqref{eq:potential-cauchy}.

The first result removes all control on escaping roots at the cost of a scalar
normalization.  This does not affect for both zero measures and heat flow.
We use ``scaled'' for the resulting polynomial and ``unscaled'' for
the original monic polynomial.

\begin{lemma}
\label{lem:projective-normalization}
Let $P_N$ be monic polynomials of degree $N$, and suppose that $\nu_{P_N}\wto\rho$ as $N\to \infty$, where
$\rho$ is a compactly supported probability measure on $\mathbb{C}$.  Fix $R>1$ such that
$\operatorname{supp}\rho\subset D(0,R)$.  We write the
zeros of $P_N$ as $\lambda_{N,1},\ldots,\lambda_{N,N}$ (counted with multiplicity) and set
\begin{equation}\label{eq:projective-scalar}
 A_N=\prod_{|\lambda_{N,j}|>R}(1+|\lambda_{N,j}|),
 \qquad \widehat P_N=A_N^{-1}P_N.
\end{equation}
Then, we have
\begin{equation}\label{eq:projective-l1}
 \frac1N\log|\widehat P_N|\longrightarrow U_\rho
 \qquad\text{as $N\to \infty$ in }L^1_{\mathrm{loc}}(\mathbb{C}).
\end{equation}
Moreover, for every $N\ge 1$ and $z\in \mathbb{C}$,
\begin{equation}\label{eq:projective-growth}
 \frac{1}{N}\log|\widehat P_N(z)|\le \log(R+1+|z|).
\end{equation}
and, for every fixed $\tau\in\mathbb{C}$,
\begin{equation}\label{eq:heated-projective-growth}
 \frac1N\log\left|
 e^{-\tau\partial_z^2/(2N)}\widehat P_N(z)\right|
 \le \log(R+1+|z|)+\frac{|\tau|}{2}.
\end{equation}
In particular, the last bound is locally uniform when $\tau$ in a compact subset of $\mathbb{C}$.
\end{lemma}

\begin{proof}
Let $J_N=\{j:|\lambda_{N,j}|>R\}$ and $k_N=|J_N|$.  Since $\rho(\{|z|\ge R\})=0$m the Portmanteau theorem gives
\begin{equation*}
    0\le \frac{k_N}{N}\le \nu(P_N)(\{|z|\ge R\})\longrightarrow 0.
\end{equation*}

Fix a compact set $K\subset \mathbb{C}$. For $|\lambda|>R$, we write
\[
 h_\lambda(z)=\log|z-\lambda|-\log(1+|\lambda|).
\]
First, we observe that
\begin{equation*}
    C_K:=\sup_{|\lambda|>R}\|h_\lambda\|_{L^1(K)}<\infty.
\end{equation*}
Indeed, on every bounded set of values of $\lambda$, this follows from local integrability and translation continuity of the logarithmic kernel. For large $|\lambda|$, the identity
\begin{equation*}
    h_\lambda(z)=\log|1-z/\lambda|-\log(1+|\lambda|^{-1})
\end{equation*}
shows that $h_\lambda\to 0$ uniformly on $K$. We imply
\begin{equation*}
        \left\|
        \frac{1}{N}\sum_{j\in J_N}h_{\lambda_{N,j}}
    \right\|_{L^1(K)}
    \le C_K\frac{k_N}{N}
    \longrightarrow 0.
\end{equation*}
Now, we consider the subprobability measures
\begin{equation*}
        \left\|
        \frac{1}{N}\sum_{j\in J_N}h_{\lambda_{N,j}}
    \right\|_{L^1(K)}
    \le C_K\frac{k_N}{N}
    \longrightarrow 0.
\end{equation*}

They are supported in $\overline D(0,R)$ and converge weakly to $\rho$, since the omitted measure has mass $\frac{k_N}{N}\to 0$. We claim that 
\begin{equation*}
     \int\log|\,\cdot-w|\,d\sigma_N(w)
    \longrightarrow U_\rho
    \qquad\text{in }L^1(K).
\end{equation*}
To verify this, for $\varepsilon>0$ we define
\begin{equation*}
     \ell_\varepsilon(z,w)
    =\log\max\{|z-w|,\varepsilon\}. 
\end{equation*}
For fixed $\varepsilon$, this kernel is bounded and continuous on $K\times \overline{D(0,R)}$.  Weak convergence, followed by dominated convergence in $z$, therefore gives
\begin{equation*}    \int\ell_\varepsilon(\,\cdot,w)\,d\sigma_N(w)
    \longrightarrow
    \int\ell_\varepsilon(\,\cdot,w)\,d\rho(w)
    \qquad\text{in }L^1(K).
\end{equation*}
The truncation error is uniformly controlled by
\begin{equation*}
\begin{aligned}
        \sup_{w\in\mathbb C}
    \int_K
    \left|
        \log|z-w|-\ell_\varepsilon(z,w)
    \right|\,dA(z)
    &\le
    \int_{|v|<\varepsilon}
        \log\frac{\varepsilon}{|v|}\,dA(v)\\
    &=\frac{\pi\varepsilon^2}{2}.
\end{aligned}
\end{equation*}
Since $\sigma_N(\mathbb{C})\le 1$ and $\rho(\mathbb{C})=1$, letting $\varepsilon\downarrow 0$ proves the claim.

The identity 
\begin{equation*}
       \frac{1}{N}\log|\widehat P_N(z)|
    =
    \int\log|z-w|\,d\sigma_N(w)
    +\frac1N\sum_{j\in J_N}h_{\lambda_{N,j}}(z)
\end{equation*}
now proves the local $L^1$ convergence statement.

For the global bounds, we wriete $\widehat P_N$ as the product of the linear factors
\begin{equation*}
        z-\lambda_{N,j}\quad(j\notin J_N),
    \qquad
    \frac{z-\lambda_{N,j}}{1+|\lambda_{N,j}|}
    \quad(j\in J_N).
\end{equation*}
Set $X=R+1+|z|$. Each factor has modulus at most $X$, and its derivative has modulus at most $1$. Thus $|\widehat P_N(z)|\le X^N$, proving the first pointwise bound. More generally, the product rule gives, for $0\le m\le N$,
\begin{equation*}
        |\widehat P_N^{(m)}(z)|
    \le \frac{N!}{(N-m)!}X^{N-m}
    \le N^mX^{N-m}.
\end{equation*}
Using the finite expansion of the heat operator, we obtain
\begin{equation*}
    \begin{aligned}
    \left|
        e^{-\tau\partial_z^2/(2N)}\widehat P_N(z)
    \right|
    &\le
    \sum_{j=0}^{\lfloor N/2\rfloor}
        \frac1{j!}
        \left(\frac{|\tau|}{2N}\right)^j
        N^{2j}X^{N-2j}\\
    &\le
    X^N\exp\left(\frac{|\tau|N}{2X^2}\right).
\end{aligned}
\end{equation*}
Taking logarithms and dividing by $N$ yields 
\begin{equation*}
        \frac1N\log
    \left|
        e^{-\tau\partial_z^2/(2N)}\widehat P_N(z)
    \right|
    \le \log X+\frac{|\tau|}{2X^2}
    \le \log X+\frac{|\tau|}{2}.
\end{equation*}
This completes the proof.

\end{proof}

\begin{remark}[Independence of the cutoff]\label{rem:cutoff}
The normalization is canonical only at exponential scale.  If $R_1<R_2$ are cutoffs with
$\supp\rho\subset D(0,R_1)$, then
\[
 0\le \frac1N\log\frac{A_N(R_1)}{A_N(R_2)}
 \le \log(1+R_2)\,\nu_{P_N}(\{R_1<|z|\le R_2\})\longrightarrow0.
\]
Thus the limiting normalized potentials do not depend on the admissible cutoff.
\end{remark}

\begin{proposition}\label{prop:scalar-defect}
Under the hypotheses of Lemma~\ref{lem:projective-normalization}, the following are equivalent:
\begin{enumerate}[label=\textnormal{(\alph*)}]
\item The sequence $(\nu_{P_N})_{N\ge 1}$ is logarithmically tight;
\item There exists $R>1$ with $\operatorname{supp}\rho\subset D(0,R)$ such that 
\begin{equation*}
        \lim_{N\to\infty}\frac{1}{N}\log A_N(R)
    =
    \lim_{N\to\infty}\frac{1}{N}
    \sum_{\substack{1\le j\le N\\|\lambda_{N,j}|>R}}
        \log(1+|\lambda_{N,j}|)
    =0.
\end{equation*}
\item $U_{\nu_{P_N}}\to U_\rho$ in $L^1_{\mathrm{loc}}(\C)$.
\end{enumerate}
In fact, convergence in \textnormal{(c)} on one bounded set of positive area
already implies \textnormal{(b)}.
\end{proposition}

\begin{proof}
Fix $R>1$ such that $\operatorname{supp}\rho\subset D(0,R)$. By definition, we have
\begin{equation*}
       \frac{1}{N}\log A_N(R)
    =\int_{|z|>R}\log(1+|z|)\,d\nu_{P_N}(z).
\end{equation*}
Since $\rho(\{|z|\ge R\})=0$, by the Portmanteau theorem, we hae $\nu_{P_N}(\{|z|\ge R\})\to 0$. Therefore, for each fixed $M>R$, we obtain
\begin{equation*}
        0\le
    \int_{R<|z|\le M}\log(1+|z|)\,d\nu_{P_N}(z)
    \le \log(1+M)\,\nu_{P_N}(\{|z|\ge R\})
    \longrightarrow 0.
\end{equation*}
Splitting the integral defining  $N^{-1}\log A_N(R)$ at $M$, taking the upper limit as $N\to \infty$, and then letting $M\to \infty$, we obtain  \textnormal{(b)} from logarithmic tightness. This argument applies to every admissible $R$. 

Conversely, if {\rm(b)} holds for one admissible $R$, then for every $M\ge R$, we have
\begin{equation*}
     0\le
    \int_{|z|>M}\log(1+|z|)\,d\nu_{P_N}(z)
    \le \frac{1}{N}\log A_N(R).
\end{equation*}
Taking the upper limit as $N\to \infty$ we get {\rm(a)}.

It remains to relate the normalization to the potentials. Since $P_N$ is monic and $\widehat P_N=\frac{P_N}{A_N(R)}$,
\begin{equation*}
      U_{\nu_{P_N}}
    =\frac{1}{N}\log|\widehat P_N|
     +\frac{1}{N}\log A_N(R)
    \qquad\text{in }L^1_{\mathrm{loc}}(\mathbb C).
\end{equation*} 
By Lemma \ref{lem:projective-normalization},the first term on the right converges to
$U_\rho$ in $L^1_{\mathrm{loc}}(\mathbb C)$.
Thus {\rm(b)} implies~{\rm(c)}.

Finally, suppose that $U_{\nu_{P_N}}\to U_\rho$ in $L^1(B)$ as $N\to \infty$
for some bounded measurable set $B$ with area $|B|>0$.
Since $A_N(R)\ge1$, the same identity gives
\[
\begin{aligned}
    |B|\,\frac{1}{N}\log A_N(R)
    &=
    \left\|U_{\nu_{P_N}}
        -\frac{1}{N}\log|\widehat P_N|\right\|_{L^1(B)}\\
    &\le
    \|U_{\nu_{P_N}}-U_\rho\|_{L^1(B)}
    +\left\|\frac{1}{N}\log|\widehat P_N|-U_\rho
      \right\|_{L^1(B)}
    \longrightarrow 0.
\end{aligned}
\]
Dividing by $|B|$ proves~{\rm(b)} and the final assertion.

\end{proof}

Throughout the Gaussian estimates, a \emph{real quadratic polynomial with
positive definite quadratic part} means
\begin{equation}\label{eq:quadratic-convention}
 Q(z)=\mathbf z^{\mathsf T}A\mathbf z+b^{\mathsf T}\mathbf z+d,
 \qquad \mathbf z=(\Rea z,\Ima z)^{\mathsf T},
\end{equation}
where $A$ is real symmetric and positive definite, $b\in\R^2$, and
$d\in\R$.  Linear and constant terms are allowed, and $Q$ itself need not
be nonnegative.  In particular, $Q(z)\ge a|z|^2-b_0$ for some $a>0$ and
$b_0<\infty$.

\begin{lemma}[Hartogs' upper bound for subharmonic limits]
\label{lem:hartogs-subharmonic}
Let $O\subset\mathbb{C}$ be open, and let $u_n$ and $u$ be subharmonic functions on $O$ such that
$u_n\to u$ in $L^1_{\mathrm{loc}}(O)$. Then,  for every compact set $K\subset O$
and every $f\in C(K;\mathbb{R})$,
\begin{equation}\label{eq:hartogs-weighted}
   \limsup_{n\to\infty}\sup_{z\in K}\bigl(u_n(z)-f(z)\bigr)
    \le \sup_{z\in K}\bigl(u(z)-f(z)\bigr).
\end{equation}
In particular, if $u$ is continuous, then for every compact set $K\subset O$ and every $\varepsilon>0$, one has $u_n\le u+\varepsilon$ on $K$ for all sufficiently large $n$. 
\end{lemma}

\begin{proof}
We first show that if $z_n\to z$ in $O$, then one has
\begin{equation*}
        \limsup_{n\to\infty}u_n(z_n)\le u(z).
\end{equation*}
Fix $r>0$ such that $\overline{D(z,2r)}\subset O$. For $n$ sufficiently large, the disk $D(z_n,r)$ lies in $D(z,2r)$. Then, by submenan inequality, we have
\begin{equation*}
        u_n(z_n)
    \le \frac{1}{\pi r^2}\int_{D(z_n,r)}u(w)\,dA(w)
       +\frac{1}{\pi r^2}
        \|u_n-u\|_{L^1(D(z,2r))}.
\end{equation*}
The second term tends to zero. For the first term, the indicators of $D(z_n,r)$ converge to that of $D(z,r)$ away from the circle $\partial D(z,r)$, which has area zero. Since $u\in L^1(D(z,2r))$, by dominated convergence theorem, we yield
\begin{equation*}
      \limsup_{n\to\infty}u_n(z_n)
    \le \frac{1}{\pi r^2}\int_{D(z,r)}u(w)\,dA(w).
\end{equation*}
As $r\downarrow0$, the disk averages converge to $u(z)$ by the submean inequality and upper semicontinuity of $u$. This proves the claim, including at points where $u(z)=-\infty$.

Now we choose a subsequence along which $\sup_K(u_n-f)$ tends to its upper limit. For each index in this subsequence, choose $z_n\in K$ at which $u_n-f$ attains its maximum. Such a point exists by upper semicontinuity. Passing to a further subsequence, we may assume that $z_n\to z\in K$. Applying the claim along this subsequence and using continuity of $f$, we obtain
\begin{equation*}
      \limsup_{n\to\infty}\sup_K(u_n-f)
    \le u(z)-f(z)
    \le \sup_K(u-f).
\end{equation*}
If $u$ is continuous, taking $f=u|_{K}$ gives the final claim.
\end{proof}

\begin{lemma}[Upper bound for Gaussian integral rates]
\label{lem:gaussian-upper-rate}
Let $(u_N)_{N\ge 1}$ be a sequence of subharmonic functions on $\mathbb{C}$. Suppose that there is a constant $C$ such that 
\begin{equation*}
    u_N(z)\le C+\log(1+|z|)
    \qquad (z\in\mathbb{C},\ N\ge 1).
\end{equation*}
Let $Q$ be a real quadratic polynomial on $\mathbb{C}\simeq\mathbb{R}^2$ whose quadratic part is positive definite. If $u_N\to W$ in $L^1_{\mathrm{loc}}(\mathbb{C})$ as $N\to \infty$ for a subharmonic funciton $W$, then
\begin{equation}
        \limsup_{N\to\infty}\frac1N
    \log\int_\C e^{N(2u_N-Q)}\,\dd A
    \le \sup_{z\in\C}\{2W(z)-Q(z)\}.
\end{equation}
If $u_N\to -\infty$ locally uniformly, then 
\begin{equation*}
     \lim_{N\to\infty}\frac1N
    \log\int_{mathbb{C}} e^{N(2u_N-Q)}\,\dd A=-\infty.
\end{equation*}
\end{lemma}

\begin{proof}
Choose $a>0,b\ge 0$ such that $Q(z)\ge a|z|^2-b$ on $\mathbb{C}$.   By the common growth bound,
there exists $R_0>0$, independent of $N$, such that
\[
    2u_N(z)-Q(z)\le -\frac a2|z|^2
    \qquad (|z|\ge R_0).
\]
Hence, for every $R\ge R_0$, integration in polar coordinates
gives
\begin{equation}
    \int_{|z|>R} e^{N(2u_N-Q)}\,\dd A
    \le 2\pi\int_R^\infty r e^{-Na r^2/2}\,\dd r
    =\frac{2\pi}{Na}\,e^{-NaR^2/2}.
\end{equation}

Suppose first that $u_N\to W$ in $L^1_{\mathrm{loc}}(\C)$.
Applying Lemma~\ref{lem:hartogs-subharmonic} on $\overline D(0,R)$ with $f=Q/2$ yields
\begin{equation*}
    \limsup_{N\to\infty}\sup_{|z|\le R}(2u_N(z)-Q(z))
    \le \sup_{|z|\le R}(2W(z)-Q(z)).
\end{equation*}

The integral over the disk is at most $\pi R^2$ times the
exponential of $N$ times the supremum on that disk. Combining
this estimate with the tail bound and using
$x+y\le 2\max\{x,y\}$ for $x,y\ge 0$, we obtain
\begin{equation*}
     \limsup_{N\to\infty}\frac{1}{N}
    \log\int_\C e^{N(2u_N-Q)}\,\dd A
    \le
    \max\left\{
        \sup_{|z|\le R}(2W(z)-Q(z)),
        -\frac{aR^2}{2}
    \right\}.
\end{equation*}
The growth bound passes to $W$ almost everywhere by local
$L^1$ convergence, and then everywhere by the submean
inequality and continuity of $z\mapsto C+\log(1+|z|)$.
In particular, $2W(z)-Q(z)\to-\infty$ as $|z|\to\infty$.
Letting $R\to\infty$, we get the first assertion.

Suppose now that $u_N\to-\infty$ locally uniformly.
For each fixed $R$, we have
$\sup_{|z|\le R}(2u_N(z)-Q(z))\to-\infty$.
The same decomposition therefore gives
\begin{equation*}
    \limsup_{N\to\infty}\frac{1}{N}
    \log\int_\C e^{N(2u_N-Q)}\,\dd A
    \le -\frac{aR^2}{2}
    \qquad (R\ge R_0).
\end{equation*}
Letting $R\to\infty$ proves the second assertion.

If $Q$ ranges over a compact family in coefficient space
whose quadratic parts have a common positive lower bound,
then $a$, $b$, and $R_0$ can be chosen independently of $Q$.
\end{proof}

\begin{lemma}[Uniform Laplace estimate]\label{lem:common-laplace}
Let $(u_N)$ be a sequence of subharmonic functions on $\mathbb{C}$
converging in $L^1_{\mathrm{loc}}(\mathbb{C})$ to a continuous
real-valued function $U$. Suppose that there is a constant $C$
such that
\begin{equation*}
    u_N(z)\le C+\log(1+|z|)
    \qquad (z\in\mathbb{C},\ N\ge1).
\end{equation*}

Let $\mathcal{Q}$ be a nonempty family of real quadratic
polynomials. For $z=x+iy$, we write $\mathbf{x}=(x,y)^{\mathsf T}$
and express each $Q\in\mathcal Q$ as
\begin{equation*}
    Q(z)=\mathbf{x}^{\mathsf T}A\mathbf{x}
         +b^{\mathsf T}\mathbf{x}+d,
\end{equation*}
where $A$ is a real symmetric positive definite $2\times2$
matrix, $b=(b_1,b_2)^{\mathsf T}\in\mathbb{R}^2$, and
$d\in\mathbb R$. Assume that the set of coefficient vectors
\begin{equation*}
    \bigl\{(A_{11},A_{12},A_{22},b_1,b_2,d)
           \mathrel{:} Q\in\mathcal Q\bigr\}
\end{equation*}
is compact in $\mathbb R^6$.
Then, one has
\begin{equation*}
    \lim_{N\to\infty}\sup_{Q\in\mathcal Q}
    \left|
        \frac1N\log\int_{\mathbb{C}}
            \exp\!\bigl(N(2u_N(z)-Q(z))\bigr)\,d A(z)
        -\sup_{z\in\mathbb{C}}\{2U(z)-Q(z)\}
    \right|=0.
\end{equation*}
\end{lemma}
\begin{proof}
The growth bound passes to $U$ almost everywhere by local
$L^1$ convergence, and hence everywhere by continuity.
By the compactness of $\mathcal Q$, we have a common positive lower
bound on the smallest eigenvalue of the quadratic parts,
as well as uniform bounds on the linear and constant
coefficients. Thus there exist $a>0$ and $b<\infty$ such that
\begin{equation*}
    Q(z)\ge a|z|^2-b
    \qquad (Q\in\mathcal Q,\ z\in\mathbb{C}).
\end{equation*}
Consequently, for all sufficiently large $R$, uniformly in
$N$ and $Q\in\mathcal Q$,
\begin{equation*}
    \int_{|z|>R} e^{N(2u_N-Q)}\,d A
    \le \frac{2\pi}{Na}\,e^{-NaR^2/2}.
\end{equation*}
The same growth estimate gives
$2U(z)-Q(z)\le -a|z|^2/2$ for all sufficiently large $|z|$.
Since
\begin{equation*}
    m:=\inf_{Q\in\mathcal Q}\{2U(0)-Q(0)\}>-\infty,
\end{equation*}

we may fix $R$ so large that the tail estimate holds and
$-aR^2/2<m$. For $D=\overline D(0,R)$, it follows that
\begin{equation*}
    \sup_{\mathbb{C}}(2U-Q)=\max_D(2U-Q)
    \qquad (Q\in\mathcal Q).
\end{equation*}

Consider any sequence $Q_N\in\mathcal Q$ converging in
coefficients to $Q_*\in\mathcal Q$. Then $Q_N\to Q_*$
uniformly on $D$. Hartogs' lemma, applied on $D$ with the
continuous function $Q_*/2$, we obtain
\begin{equation*}
    \limsup_{N\to\infty}\sup_D(2u_N-Q_N)
    \le \max_D(2U-Q_*).
\end{equation*}
Here we have $U$ is subharmonic, as follows by passing to the limit
in the distributional subharmonicity inequality and using
continuity of $U$. Bounding the integral on $D$ by its area
times the maximum of the integrand and using the tail estimate
on its complement, we obtain
\begin{equation*}
    \limsup_{N\to\infty}\frac1N
    \log\int_{\mathbb{C}} e^{N(2u_N-Q_N)}\,d A
    \le \max_D(2U-Q_*).
\end{equation*}

For the reverse bound, choose $z_*$ at which $2U-Q_*$
attains its maximum. On any fixed disk $B$ centered at $z_*$,
Jensen's inequality gives the following
\[
    \frac1N\log\int_{\mathbb{C}} e^{N(2u_N-Q_N)}\,d A
    \ge \frac{\log|B|}{N}
       +\frac1{|B|}\int_B(2u_N-Q_N)\,d A.
\]
Since $u_N\to U$ in $L^1(B)$ and $Q_N\to Q_*$ uniformly
on $B$, the right-hand side converges to the average of
$2U-Q_*$ over $B$. Letting the radius of $B$ decrease to
zero and using continuity gives the lower bound
$2U(z_*)-Q_*(z_*)$.

Finally, since all maxima lie in $D$,
\begin{equation*}
    \left|\sup_{\mathbb{C}}(2U-Q_N)-\sup_{\mathbb{C}}(2U-Q_*)\right|
    \le \sup_D|Q_N-Q_*|\longrightarrow 0.
\end{equation*}
If the asserted uniform convergence failed, there would be a subsequence of indices and a corresponding sequence of weights for which the absolute difference in the statement stayed bounded away from zero. Compactness would give us a
further subsequence of weights converging in coefficients.
The preceding argument along that subsequence gives a contradiction.
\end{proof}

\begin{proposition}[Laplace principle for the normalized polynomials]
\label{prop:projective-laplace}
Under the hypotheses of Lemma~\ref{lem:projective-normalization},
let $\widehat P_N$ be the normalized polynomial defined there.
Suppose that the logarithmic potential $U_\rho$ is continuous
on $\mathbb{C}$. Then, for every real quadratic polynomial $Q$ on
$\mathbb{C}$ with positive definite quadratic part,
\begin{equation}\label{eq:projective-laplace}
    \lim_{N\to\infty}\frac{1}{N}\log
    \int_{\mathbb{C}} |\widehat P_N(z)|^2 e^{-NQ(z)}\,d A(z)
    =
    \sup_{z\in\mathbb{C}}\{2U_\rho(z)-Q(z)\}.
\end{equation}
The convergence is uniform as $Q$ ranges over any family
$\mathcal Q$ satisfying the hypotheses of
Lemma~\ref{lem:common-laplace}. For such a family, the same
uniform limit holds with $d A(z)$ replaced by
$c_N(Q)\,d A(z)$, provided that $c_N(Q)>0$ and
\begin{equation*}
    \sup_{Q\in\mathcal Q}\frac{|\log c_N(Q)|}{N}
    \longrightarrow 0 \qquad \text{as } N\to \infty.
\end{equation*}
\end{proposition}

\begin{proof}
We set $u_N=N^{-1}\log|\widehat P_N|$. Since $\widehat P_N$
is a nonzero polynomial, $u_N$ is subharmonic on $\mathbb{C}$. By
Lemma~\ref{lem:projective-normalization}, one has
\begin{equation*}
    u_N\longrightarrow U_\rho
    \quad\text{in }L^1_{\mathrm{loc}}(\mathbb{C}),
    \qquad
    u_N(z)\le \log(R+1+|z|)
    \le \log(R+1)+\log(1+|z|),    
\end{equation*}
where $R$ is the fixed cutoff used to define $\widehat{P}_N$.
Since $U_\rho$ is continuous and
\begin{equation*}
    |\widehat P_N(z)|^2 e^{-NQ(z)}
    =e^{N(2u_N(z)-Q(z))},
\end{equation*}

using Lemma~\ref{lem:common-laplace}, we imply that
\eqref{eq:projective-laplace} uniformly for $Q\in\mathcal Q$.
The assertion for a fixed $Q$ follows by taking the singleton
family $\{Q\}$.

Finally, multiplication of the measure by $c_N(Q)$ adds
$N^{-1}\log c_N(Q)$ to the normalized logarithm of the
integral. By assumption, this term tends to zero uniformly
for $Q\in\mathcal{Q}$.
\end{proof}

\begin{lemma}\label{lem:l1-pot}
Let $(\rho_N)$ be a sequence of probability measures on $\mathbb{C}$
with finite logarithmic moments. Suppose that $\rho_N\wto\rho$
and that $(\rho_N)$ is logarithmically tight in the sense of
\eqref{eq:log-tight}. Then $\rho$ has finite logarithmic moment and
\begin{equation}\label{eq:l1-pot}
    U_{\rho_N}\longrightarrow U_\rho
    \qquad\text{in }L^1_{\mathrm{loc}}(\mathbb{C}).
\end{equation}
If $U_\rho$ is continuous, then for every nonempty compact
set $K\subset\mathbb{C}$,
\begin{equation}\label{eq:hartogs-upper}
    \limsup_{N\to\infty}\sup_{z\in K}
    \bigl(U_{\rho_N}(z)-U_\rho(z)\bigr)\le   0.
\end{equation}
\end{lemma}

\begin{proof}
We write $L(w)=\log(1+|w|)$. For each $R>0$,
$L(w)\mathbf 1_{\{|w|>R\}}$ is nonnegative and lower
semicontinuous. Therefore, by Portmanteau's theorem, we have
\begin{equation*}
    \int_{|w|>R}L(w)\,d\rho(w)
    \le \liminf_{N\to\infty}
        \int_{|w|>R}L(w)\,d\rho_N(w).
\end{equation*}
By logarithmic tightness, the right-hand side tends to zero
as $R\to\infty$. In particular, $\rho$ has finite logarithmic
moment. Splitting the integral at a sufficiently large fixed
radius also gives $\sup_N\int L\,d\rho_N<\infty$.

Fix a compact set $K\subset D(0,M)$ and take $R>2M+2$.
Choose a continuous function $0\le\chi_R\le1$ equal to one
on $\overline D(0,R)$ and zero outside $D(0,2R)$.
For $0<\varepsilon<1$, we set
\begin{equation*}  
    \ell_\varepsilon(z,w)=\log\max\{|z-w|,\varepsilon\}.
\end{equation*}
For each $z\in K$, the function
$w\mapsto\chi_R(w)\ell_\varepsilon(z,w)$ is bounded and
continuous. Its bound is uniform in $z\in K$ for fixed $R$
and $\varepsilon$. Weak convergence followed by dominated
convergence on $K$ thus gives
\begin{equation*}
    \int \chi_R(w)\ell_\varepsilon(\cdot,w)\,d\rho_N(w)
    \longrightarrow 
    \int \chi_R(w)\ell_\varepsilon(\cdot,w)\,d\rho(w)
    \qquad\text{in }L^1(K).
\end{equation*}
To remove the truncation at the singularity, we observe that
\begin{equation*}
    \sup_{w\in\mathbb{C}}\int_K
    \bigl|\ell_\varepsilon(z,w)-\log|z-w|\bigr|\,d A(z)
    \le 2\pi\int_0^\varepsilon
           r\log(\varepsilon/r)\,\dd r
    =\frac{\pi\varepsilon^2}{2}.
\end{equation*}

Integrating this estimate against either probability measure
and letting $\varepsilon\downarrow0$ proves convergence of
the potentials with the cutoff $\chi_R$.

It remains to remove $\chi_R$. For $z\in K$ and $|w|>R$,
we have $|z-w|>1$ and $|z-w|\le(1+|w|)^2$. Thus, for
$\nu=\rho_N$ or $\nu=\rho$, one has
\begin{equation*}
    \left\|\int (1-\chi_R(w))\log|\cdot-w|\,d\nu(w)
    \right\|_{L^1(K)} 
    \le   2|K|\int_{|w|>R}L(w)\,d\nu(w),
\end{equation*}
where $|K|$ denotes planar Lebesgue measure. Taking the upper limit in $N$ and then letting $R\to\infty$ proves
\eqref{eq:l1-pot}.

Finally, from $|z-w|\le(1+|z|)(1+|w|)$ we imply
\begin{equation}\label{eq:potential-global-upper}
    U_{\rho_N}(z)
    \le \log(1+|z|)+\int\log(1+|w|)\,d\rho_N(w).
\end{equation}
The potentials are subharmonic. When $U_\rho$ is continuous,
Hartogs' lemma applied on $K$ with $f=U_\rho|_K$ gives
\eqref{eq:hartogs-upper}.
\end{proof}
Weak convergence alone already gives strong local convergence of Cauchy
transforms below the critical exponent of the planar kernel.

\begin{lemma}\label{lem:cauchy-lp}
Let $(\rho_N)_{N\ge 1}$ be a sequence of probability measures on $\mathbb{C}$
converging weakly to a probability measure $\rho$. Then, for
every compact set $B\subset\mathbb{C}$ and every $1\le p<2$,
\begin{equation}\label{eq:cauchy-lp}
    \|G_{\rho_N}-G_\rho\|_{L^p(B)}\longrightarrow   0 \qquad \text{as } N\to \infty.
\end{equation}
\end{lemma}

\begin{proof}
Fix a compact set $B\subset\mathbb{C}$ and $1\le p<2$. For
$\varepsilon>0$, we define
\begin{equation*}
    k_\varepsilon(\zeta)
    =\frac{\overline{\zeta}}{\max\{|\zeta|^2,\varepsilon^2\}}.
\end{equation*}

This kernel is continuous, is bounded by $\varepsilon^{-1}$,
and agrees with $1/\zeta$ for $|\zeta|\ge\varepsilon$.
For a probability measure $\nu$, we write
\begin{equation*}
    G_{\nu,\varepsilon}(z)
    =\int_{\mathbb{C}} k_\varepsilon(z-w)\,d\nu(w).
\end{equation*}
For each fixed $z$, weak convergence gives
$G_{\rho_N,\varepsilon}(z)\to G_{\rho,\varepsilon}(z)$.
Since both transforms are bounded by $\varepsilon^{-1}$ and
$B$ has finite area, dominated convergence gives
\begin{equation*}
    \|G_{\rho_N,\varepsilon}-G_{\rho,\varepsilon}\|_{L^p(B)}
    \longrightarrow      0
    \qquad\text{for each fixed }\varepsilon>0.
\end{equation*}
To remove the regularization, we observe that, for $\zeta \ne  0$, 
\begin{equation*}
    \left|\frac1\zeta-k_\varepsilon(\zeta)\right|
    \le \frac{\mathbf 1_{\{|\zeta|<\varepsilon\}}}{|\zeta|}.
\end{equation*}
Using Minkowski's integral inequality and translation invariance
of Lebesgue measure, for every
probability measure $\nu$, we have
\begin{equation*}
\begin{aligned}
    \|G_\nu-G_{\nu,\varepsilon}\|_{L^p(B)}
    &\le \int_{\mathbb{C}}
       \left(
          \int_{B\cap D(w,\varepsilon)}|z-w|^{-p}\,d A(z)
       \right)^{1/p}d\nu(w)\\
    &\le
       \left(2\pi\int_0^\varepsilon r^{1-p}\,d r\right)^{1/p}
     = \left(\frac{2\pi}{2-p}\right)^{1/p}
       \varepsilon^{(2-p)/p}.
\end{aligned}
\end{equation*}
This bound also shows that the defining Cauchy integral is
absolutely convergent for almost every $z\in B$. Applying
the triangle inequality with $\nu=\rho_N$ and $\nu=\rho$, we obtain
\begin{equation*}
    \limsup_{N\to\infty}
    \|G_{\rho_N}-G_\rho\|_{L^p(B)}
    \le 2\left(\frac{2\pi}{2-p}\right)^{1/p}
       \varepsilon^{(2-p)/p}.
\end{equation*}
Letting $\varepsilon\downarrow 0$ then we obtain the claim.
\end{proof}
\begin{remark}
The range $1\le p<2$ in Lemma~\ref{lem:cauchy-lp} is sharp.
Indeed, let $\rho_N=\delta_{1/N}$ and $\rho=\delta_0$.
Then $\rho_N\wto\rho$, whereas
\begin{equation*}
    G_{\rho_N}(z)-G_\rho(z)
    =\frac{1}{z-1/N}-\frac{1}{z}
    =\frac{1/N}{z(z-1/N)}.
\end{equation*}
For $0<|z|<1/(2N)$, we have $|z-1/N|\le 3/(2N)$, and hence one has
\begin{equation*}
    |G_{\rho_N}(z)-G_\rho(z)|\ge \frac{2}{3|z|}.
\end{equation*}
Since $|z|^{-2}$ has infinite integral over every disk centered
at the origin, $G_{\rho_N}-G_\rho$ has infinite $L^2$ norm on
the unit disk for every $N$. Thus weak convergence alone does not imply the conclusion of Lemma~\ref{lem:cauchy-lp} at $p=2$.
\end{remark}

\begin{proposition}[Laplace principle for monic polynomials]
\label{prop:laplace}
Let $p_N$ be a monic polynomial of degree $N$. Suppose that
$\nu_{p_N}\wto\rho$, that $(\nu_{p_N})_{N\ge 1}$ is logarithmically
tight, and that $U_\rho$ is continuous. Then, for every real
quadratic polynomial $Q$ on $\mathbb{C}\simeq\mathbb{R}^2$ with positive
definite quadratic part,
\begin{equation}\label{eq:laplace}
    \lim_{N\to\infty}\frac1N\log
    \int_{\mathbb{C}} |p_N(z)|^2 e^{-NQ(z)}\,d A(z)
    =\sup_{z\in\mathbb{C}}\{2U_\rho(z)-Q(z)\}.
\end{equation}
The convergence is uniform as $Q$ ranges over any family
$\mathcal Q$ of such polynomials whose coefficient vectors
form a compact set. The same uniform limit holds if the
integral is multiplied by a positive scalar $c_N(Q)$ satisfying
\begin{equation*}
    \sup_{Q\in\mathcal Q}\frac{|\log c_N(Q)|}{N}
    \longrightarrow 0.
\end{equation*}
\end{proposition}

\begin{proof}
Since $p_N$ is monic, its factorization gives
\begin{equation*}
    u_N(z):=\frac1N\log|p_N(z)|
    =\int_{\mathbb{C}}\log|z-w|\,d\nu_{p_N}(w).
\end{equation*}
Thus $u_N$ is subharmonic, and by Lemma~\ref{lem:l1-pot} we have
$u_N\to U_\rho$ in $L^1_{\mathrm{loc}}(\mathbb{C})$.

By logarithmic tightness, there is a radius $R$ such that we have
\begin{equation*}
    \int_{|w|>R}\log(1+|w|)\,d\nu_{p_N}(w)\le 1
\end{equation*}
for all sufficiently large $N$. The contribution from $|w|\le R$
is at most $\log(1+R)$. Since each empirical measure has finite
support, the finitely many remaining indices also have finite
logarithmic moments. Hence, one obtains
\begin{equation*}
    C:=\sup_N\int_{\mathbb{C}}\log(1+|w|)\,d\nu_{p_N}(w)<\infty.
\end{equation*}
Using $|z-w|\le(1+|z|)(1+|w|)$, we obtain
\begin{equation*}
    u_N(z)\le C+\log(1+|z|)
    \qquad (z\in\mathbb{C},\ N\ge1).
\end{equation*}

All hypotheses of Lemma~\ref{lem:common-laplace} are now
satisfied. Since $e^{2Nu_N}=|p_N|^2$, that lemma gives
\eqref{eq:laplace} with the asserted uniformity in $Q$.
Multiplication by $c_N(Q)$ adds $N^{-1}\log c_N(Q)$ to the
normalized logarithm, and this term tends to zero uniformly
on $\mathcal Q$.
\end{proof}
\begin{remark}[Effect of a single distant zero]\label{rem:tails}
Let $r_{N-1}$ be monic of degree $N-1$, with all its zeros
in a fixed disk, and suppose that $\nu_{r_{N-1}}\wto\rho$.
Fix $\alpha>0$ and we set
\begin{equation*} 
    p_N(z)=(z-e^{\alpha N})r_{N-1}(z).
\end{equation*}
The empirical zero measures still converge weakly to $\rho$, since
\begin{equation*}
    \nu_{p_N}
    =\frac{N-1}{N}\nu_{r_{N-1}}+\frac1N\delta_{e^{\alpha N}}.
\end{equation*}
However, for every fixed $R$ larger than the common bound on
the moduli of the zeros of $r_{N-1}$, we have, for all
sufficiently large $N$,
\begin{equation*}
    \int_{|w|>R}\log(1+|w|)\,\dd\nu_{p_N}(w)
    =\frac1N\log(1+e^{\alpha N})\longrightarrow    \alpha.
\end{equation*}
Thus $(\nu_{p_N})_{N\ge 1}$ fails the logarithmic tightness condition.

Choose such an $R$ with $R>1$. The normalization
in~\eqref{eq:projective-scalar} gives
$A_N(R)=1+e^{\alpha N}$ for all sufficiently large $N$.
By Remark~\ref{rem:cutoff}, the limit
$N^{-1}\log A_N(R)\to\alpha$ holds for every admissible cutoff.
Writing $\widehat p_N=p_N/A_N(R)$ and applying
Lemma~\ref{lem:projective-normalization}, we obtain
\begin{equation*}
    \frac1{N}\log|p_N|
    =\frac{1}N\log|\widehat p_N|+\frac1{N}\log A_N(R)
    \longrightarrow U_\rho+\alpha
    \qquad\text{in }L^1_{\mathrm{loc}}(\mathbb{C}) \qquad \text{as }N\to \infty.
\end{equation*}

If $U_\rho$ is continuous and $Q$ is a real quadratic polynomial
with positive definite quadratic part, then
Proposition~\ref{prop:projective-laplace} gives
\begin{equation*}
\begin{aligned}
    \lim_{N\to\infty}\frac{1}N\log
    \int_{\mathbb{C}} |p_N(z)|^2e^{-NQ(z)}\,d A(z)
    &=\lim_{N\to\infty}\left[
       \frac{2}{N}\log A_N(R)
       +\frac1{N}\log
        \int_{\mathbb{C}}|\widehat p_N(z)|^2e^{-NQ(z)}\,d A(z)
       \right]\\
    &=2\alpha+\sup_{z\in\mathbb{C}}\{2U_\rho(z)-Q(z)\}.
\end{aligned}
\end{equation*}
Thus the distant zero shifts the rate in~\eqref{eq:laplace}
by exactly $2\alpha$.

When $\rho=\mu_{S,c_0}$ with $|c_0|<S$, Theorem~\ref{thm:main}(i)
still gives the limiting zero measure $\mu_{S,c}$ after heat flow
for $|c|<S$. At $|c|=S$, the shift above affects the monic norm
asymptotic used in the proof. Whether the zero measures converge
at the boundary under weak convergence alone is a separate question.
\end{remark}

\section{Elliptic potentials and confocal monotonicity}
\label{sec:ellipse-potential}

Fix $S>0$ and $c\in\mathbb{C}$ with $|c|<S$. Recall that $\mu_{S,c}$
is the uniform probability measure on the filled ellipse $E_{S,c}$
and that $U_{S,c}$ denotes its logarithmic potential. Taking
$v=S$ and $a=0$ in \eqref{eq:Q} gives the quadratic form
\begin{equation}\label{eq:ell-q}
    Q_{S,c,0}(z)
    =\frac{S|z|^2-\Rea(\overline c\,z^2)}{S^2-|c|^2}.
\end{equation}
We introduce the quadratic obstacle by
\begin{equation}\label{eq:V-definition}
    V_{S,c}(z)
    =\frac12 Q_{S,c,0}(z)+\frac12(\log S-1).
\end{equation}
Proposition~\ref{prop:obstacle} shows that $U_{S,c}$ agrees with
$V_{S,c}$ on $E_{S,c}$. On $\mathbb{C}\setminus E_{S,c}$, the potential
$U_{S,c}$ is harmonic and satisfies $U_{S,c}<V_{S,c}$.

We also use a probability measure on $\partial E_{S,c}$. Let
$\Phi$ be uniform on $[0,2\pi)$ and let $\alpha_{S,c}$ be the
law of the random point
\begin{equation}\label{eq:alpha-param}
    \sqrt S\,e^{i\Phi}+\frac{c}{\sqrt S}\,e^{-i\Phi}.
\end{equation}
The map $w\mapsto\sqrt S\,w+c/(\sqrt S\,w)$ sends the exterior
of the unit disk conformally onto the exterior of $E_{S,c}$ and
fixes infinity. Thus $\alpha_{S,c}$ is harmonic measure on
$\partial E_{S,c}$ with pole at infinity. It coincides with
normalized arclength precisely when $c=0$. As we show below,
its logarithmic potential satisfies
\begin{equation*}
    U_{\alpha_{S,c}}(z)=\frac12\log S
    \qquad (z\in E_{S,c}). 
\end{equation*}

\begin{proposition}\label{prop:obstacle}
Let $S>0$ and $|c|<S$. Then
\begin{equation}\label{eq:obstacle}
    U_{S,c}(z)\le V_{S,c}(z)
    \qquad (z\in\mathbb{C}),
\end{equation}
with equality if and only if $z\in E_{S,c}$. Moreover, the
function
\begin{equation}\label{eq:g-ellipse}
    g_{S,c}(z)=U_{\alpha_{S,c}}(z)-\frac12\log S
\end{equation}
is continuous, vanishes on $E_{S,c}$, is strictly positive on
$\mathbb{C}\setminus E_{S,c}$, and tends to infinity as $|z|\to\infty$.
Finally, we have
\begin{equation}\label{eq:V-alpha}
    \int_{\partial E_{S,c}}V_{S,c}(z)\,d\alpha_{S,c}(z)
    =\frac12\log S.
\end{equation}
\end{proposition}
The set $\{z\in\mathbb{C}:U_{S,c}(z)=V_{S,c}(z)\}$ is called the
\emph{contact set}; by Proposition~\ref{prop:obstacle}, it is
the filled ellipse $E_{S,c}$.
\begin{proof}
We write $c=|c|e^{2i\theta}$, taking $\theta=0$ if $c=0$, and
put $r=|c|/S$. By the change of variables
$z=\sqrt S\,e^{i\theta}\zeta$, the elliptic law $\mu_{1,r}$
is carried to $\mu_{S,c}$, and
\begin{equation*}
    U_{S,c}(z)=\tfrac1{2}\log S+U_{1,r}(\zeta),
    \qquad
    V_{S,c}(z)=\tfrac{1}2\log S+V_{1,r}(\zeta).
\end{equation*}
It therefore suffices to prove \eqref{eq:obstacle} for $S=1$
and $0 \le r<1$.

The map $W\mapsto W+r/W$ sends $|W|>1$ conformally onto
$\mathbb{C} \setminus E_{1,r}$. The Cauchy transform of the elliptic
law is given by
\begin{equation*}
    2\partial_z U_{1,r}(z)=
    \begin{cases}
       \dfrac{\overline z-rz}{1-r^2}, & z\in E_{1,r},\\[6pt]
       W^{-1}, & z=W+r/W,\quad |W|>1.
    \end{cases}
\end{equation*}
Indeed, the two expressions agree at $z=w+r/w$, $|w|=1$, where both equal $w^{-1}$. The resulting continuous function has distributional $\bar\partial$ equal to
$(1-r^2)^{-1}\mathbf 1_{E_{1,r}}$, which is also the
$\bar\partial$ of the Cauchy transform of $\mu_{1,r}$.
Their difference is entire and tends to zero at infinity,
so it vanishes (cf.~\cite[Lemma~3.7]{Assiotis2026}).

The interior expression equals $2\partial_z V_{1,r}$.
Thus $U_{1,r}-V_{1,r}$ is constant in the interior of the
ellipse. In the exterior, integration using
$d z=(1-rW^{-2})\,d W$ gives
\begin{equation*}
U_{1,r}(W+r/W)
    =\log|W|+\frac r2\Rea(W^{-2}).
\end{equation*}

The integration constant is fixed by
$U_{1,r}(z)-\log|z|\to0$ as $|z|\to\infty$.
At $W=1$, the exterior formula gives $U_{1,r}(1+r)=r/2$
by continuity. Since $Q_{1,r,0}(1+r)=1+r$, we also have
$V_{1,r}(1+r)=r/2$. Hence the interior constant is zero,
and $U_{1,r}=V_{1,r}$ on the closed ellipse.

To prove strict inequality outside, we write $R=|W|^2>1$ and
$d=\cos(2\arg W)$. Substitution into the two potentials, we have
\begin{equation*}
    2(V_{1,r}-U_{1,r})(W+r/W)
    =F_r(R)+\frac{r(1-d)(R-1)^2}{R(1-r^2)},
    \qquad
    F_r(R)=\frac{(R-1)(R+r)}{R(1+r)}-\log R.
\end{equation*}
The second term is nonnegative. Since $F_r(1)=0$ and
\begin{equation*}
    F_r'(R)=\frac{(R-1)(R-r)}{R^2(1+r)}>0
    \qquad (R>1),
\end{equation*}
the first term is strictly positive. This proves
\eqref{eq:obstacle} and identifies its equality set.

We now return to general $S$ and $c$. We write
\begin{equation*}
    F(w)=\sqrt S\,w+\frac{c}{\sqrt S\,w},
\end{equation*}
and let $w_1,w_2$ be the roots, counted with multiplicity, of
\begin{equation*}
    w^2-\frac{z}{\sqrt S}w+\frac cS=0.
\end{equation*}
On $|w|=1$ we have
$\big|F(w)-z\big|=\sqrt S\,|w-w_1|\,|w-w_2|$.
Averaging the logarithm over the unit circle, one has
\begin{equation*}
    U_{\alpha_{S,c}}(z)
    =\tfrac1{2}\log S
     +\log\max\{1,|w_1|\}+\log\max\{1,|w_2|\}.
\end{equation*}
Applying Jensen's formula to the linear polynomial $w\mapsto w-a$, we obtain
\begin{equation*}
    \frac{1}{2\pi}\int_0^{2\pi}\log|e^{i\phi}-a|d\phi
    =\log\max\{1,|a|\}, \qquad a\in\mathbb{C}.
\end{equation*}
For $|a|=1$, the identity follows by radial approximation,
since the logarithmic singularity is integrable.

If $z\in E_{S,c}$, both roots have modulus at most one,
since $F$ maps $|w|>1$ onto the exterior of the ellipse.
If $z=F(W)$ with $|W|>1$, the roots are $W$ and $c/(SW)$, and the latter has modulus less than one. Thus, we get
\begin{equation}
    g_{S,c}(z)=0\quad(z\in E_{S,c}),\qquad
    g_{S,c}(F(W))=\log|W|\quad(|W|>1).
\end{equation}
The map $F$ extends to a homeomorphism from $\{|W|\ge  1\}$
onto $\mathbb{C}\setminus\operatorname{int}E_{S,c}$. Hence, as
$z=F(W)$ approaches $\partial E_{S,c}$ from the exterior,
$|W|\to    1$ and $g_{S,c}(z)=\log|W|\to    0$. Since $g_{S,c}$
vanishes on $E_{S,c}$, it is continuous across the boundary.
Moreover, $F(W)/W\to\sqrt{S}$ as $|W|\to\infty$, hence one has
\begin{equation*}
    g_{S,c}(z)=\log|z|-\tfrac{1}2\log S+o(1)
    \qquad (|z|\to\infty).
\end{equation*}
In particular, $g_{S,c}$ is proper.

Finally, on the boundary, direct substitution gives
\begin{equation*}
    Q_{S,c,0}(F(e^{i\phi}))
    =1+\Rea\!\left(\frac{\overline c}{S}e^{2i\phi}\right).
\end{equation*}
Since $\alpha_{S,c}$ is the law of $F(e^{i\Phi})$ for $\Phi$
uniform on $[0,2\pi)$, we have
\begin{equation*}
    \int_{\partial E_{S,c}} Q_{S,c,0}(z)\,d\alpha_{S,c}(z)
    =\frac{1}{2\pi}\int_0^{2\pi}
      \left(1+\Rea\!\left(\frac{\overline c}{S}e^{2i\phi}\right)\right)
      d\phi
    =1,
\end{equation*}
where the last equality follows from
$\int_0^{2\pi}e^{2i\phi}\,d\phi=0$. Thus, we yield
\begin{equation*}
    \int_{\partial E_{S,c}} V_{S,c}(z)\,d\alpha_{S,c}(z)
    =\frac{1}2+\frac12(\log S-1)
    =\frac1{2}\log S,
\end{equation*}
which proves \eqref{eq:V-alpha}.
\end{proof}

We shall need a comparison between confocal ellipses.  Notice that $E_{S,c}$
is increasing in $S>|c|$ when $c$ is fixed.

\begin{lemma}[Monotonicity for confocal ellipses]
\label{lem:confocal}
Fix $c\in\mathbb{C}$ and let $|c|<S\le R$. Then, one has
\begin{equation}\label{eq:confocal-monotone}
    U_{S,c}(z)\le U_{R,c}(z)
    \qquad (z\in\mathbb{C}).
\end{equation}
If $S<R$, equality holds precisely on
$\mathbb{C} \setminus\operatorname{int}E_{R,c}$.
\end{lemma}

\begin{proof}
We first compare the potentials outside the larger ellipse.
For every $T>|c|$ and $k\ge   0$, from the disk representation of
$\mu_{T,c}$, we have
\begin{equation*}
    \int\limits_{\mathbb{C}} w^{2k}\,d\mu_{T,c}(w)
    =\frac1{k+1}\binom{2k}{k}c^k,
    \qquad
    \int\limits_{\mathbb{C}} w^{2k+1}\,d\mu_{T,c}(w)=0.
\end{equation*}
Indeed, in the expansion of
$(\sqrt{T}u+c\overline u/\sqrt{T})^m$, integration over the unit disk eliminates every term in which the powers of $u$ and $\overline u$ differ. For $m=2k$, the surviving term
contains $|u|^{2k}$, whose mean over the disk is $\frac1{k+1}$.

These moments are independent of $T$. Hence, for $|z|$ sufficiently large, the convergent expansion
\begin{equation*}
    U_{T,c}(z)=\log|z|-\Rea\sum_{m=1}^{\infty}
       \frac{1}{m z^m}\int\limits_{\mathbb{C}}w^m\,d\mu_{T,c}(w)
\end{equation*}
gives $U_{S,c}(z)=U_{R,c}(z)$. Since
$E_{S,c}\subset E_{R,c}$, the difference of the two potentials
is harmonic on the connected exterior of $E_{R,c}$. It vanishes
there by unique continuation. Both potentials are continuous, so they also agree on $\partial E_{R,c}$.

It remains to consider $S<R$ and $z\in\operatorname{int}E_{R,c}$.
After a rotation, we may assume that $c=r\ge0$. Write $z=x+iy$.
The ellipse $E_{T,r}$ has semiaxes $(T+r)/\sqrt{T}$ and
$(T-r)/\sqrt{T}$, both strictly increasing for $T>r$. For
$z\in\operatorname{int}E_{T,r}$, by Proposition~\ref{prop:obstacle} we have
\begin{equation*}
    U_{T,r}(z)
    =\frac{1}2\left(\frac{x^2}{T+r}+\frac{y^2}{T-r}\right)
     +\frac1{2}(\log T-1).
\end{equation*}

Differentiating at fixed $z$, we obtain
\begin{equation*}
    \partial_T U_{T,r}(z)
    =\frac{1}{2T}
      \left(1-\frac{T x^2}{(T+r)^2}
               -\frac{T y^2}{(T-r)^2}\right)>0,
\end{equation*}
where the strict inequality is exactly the condition
$z\in\operatorname{int}E_{T,r}$.

If $z\in E_{S,r}$, set $T_0=S$. Otherwise, the strict
increase and continuity of the semiaxes give a unique
$T_0\in(S,R)$ such that $z\in\partial E_{T_0,r}$. In this
case the exterior comparison, applied to $S$ and $T_0$, gives
$U_{S,r}(z)=U_{T_0,r}(z)$. In either case, $z$ lies in the
interior of $E_{T,r}$ for every $T_0<T\le R$. The
formula for $U_{T,r}(z)$ holds also at $T=T_0$ by
Proposition~\ref{prop:obstacle}. Therefore, by integrating the strict
derivative inequality, we have
\begin{equation*}
    U_{R,r}(z)>U_{T_0,r}(z)=U_{S,r}(z).
\end{equation*}
This proves the claim.
\end{proof}
For later computations define
\begin{equation}\label{eq:Lmap}
 L_{S,c}(u)=\sqrt S\,u+\frac c{\sqrt S}\overline u,\qquad |u|<1.
\end{equation}
If $|c|<v<S$ and $a=(S-v)u/\sqrt S$, direct substitution gives
\begin{align}
 Q_{S,c,0}(L_{S,c}(u))
 &=|u|^2+\Rea\!\left(\frac{\overline c}{S}u^2\right),
 \label{eq:Q-at-L1}\\
 Q_{v,c,a}(L_{S,c}(u))
 &=\frac vS|u|^2+\Rea\!\left(\frac{\overline c}{S}u^2\right).
 \label{eq:Q-at-L2}
\end{align}

\section{Gaussian norm rates and recovery of the planar zero law}
\label{sec:planar}

We first compute the Gaussian norm rates for elliptic input.  Their
independence of the elliptic parameter is the identity that makes exact
norm transfer compatible with the claimed evolution.  We then prove that
the transferred rates identify the limiting zero measure.

\subsection{Gaussian norm rates before and after heat flow}
\label{sec:gaussian-rates}

\begin{proposition}[Gaussian norm asymptotics for elliptic input]
\label{prop:elliptic-input-rate}
Fix $S>0$ and $c\in\mathbb{C}$ with $|c|<S$. Let $P_N$ be monic polynomials
of degree $N$ whose empirical zero measures converge weakly to
$\mu_{S,c}$, and let $\widehat{P}_N$ be the normalization from
Lemma~\ref{lem:projective-normalization}. For every $v\in(|c|,S]$
and $u\in\mathbb{D}$, set $a=(S-v)u/\sqrt{S}$. Then
\begin{equation}\label{eq:elliptic-input-rate}
 \lim_{N\to\infty}\frac1{N}\log
 \int\limits_{\mathbb{C}}|\widehat{P}_N(z)|^2\,d\gamma_{N;v,c,a}(z)
 =\log S-1+\left(1-\frac vS\right)|u|^2.
\end{equation}
In particular, the limit is independent of $c$.
\end{proposition}

\begin{proof}
The potential $U_{S,c}$ is continuous, and the Gaussian normalizing
factor $N/(\pi\sqrt{v^2-|c|^2})$ has logarithm $o(N)$.
Proposition~\ref{prop:projective-laplace} therefore identifies the
limit in \eqref{eq:elliptic-input-rate} with
\begin{equation*}
     \sup_{z\in\mathbb{C}}\bigl\{2U_{S,c}(z)-Q_{v,c,a}(z)\bigr\}.
\end{equation*}

By the obstacle inequality \eqref{eq:obstacle}, we have
\begin{equation}\label{eq:elliptic-input-majorant}
 2U_{S,c}(z)-Q_{v,c,a}(z)
 \le \log S-1+Q_{S,c,0}(z)-Q_{v,c,a}(z),
\end{equation}
with the equality achieved when $z\in E_{S,c}$.

Suppose that $v<S$ and we set
\begin{equation*}
 z_* = L_{S,c}(u)
     = \sqrt S\,u+\frac{c}{\sqrt S}\overline u.
\end{equation*}
Then $z_*-a=(vu+c\overline u)/\sqrt{S}$. Expanding
$Q_{S,c,0}(z_*+h)$ and $Q_{v,c,a}(z_*+h)$ in $h$, we find that
both have linear term $2\Rea(\overline u h)/\sqrt S$.
Subtracting and using \eqref{eq:Q-at-L1} and \eqref{eq:Q-at-L2}
for the constant terms, we have
\begin{equation*}
 Q_{S,c,0}(z_*+h)-Q_{v,c,a}(z_*+h)
 =\left(1-\frac vS\right)|u|^2
   +Q_{S,c,0}(h)-Q_{v,c,0}(h).
\end{equation*}
In coordinates along the axes of the ellipse, the quadratic form
$Q_{S,c,0}(h)-Q_{v,c,0}(h)$ is diagonal, with coefficients
\begin{equation*}
 \frac1{S+|c|}-\frac1{v+|c|}
 \qquad\text{and}\qquad
 \frac1{S-|c|}-\frac1{v-|c|}.
\end{equation*}
Both coefficients are negative. Thus the right-hand side of
\eqref{eq:elliptic-input-majorant} is uniquely maximized at $z_*$.
Since $u\in\mathbb{D}$, the point $z_*$ lies in $E_{S,c}$, where
equality holds in \eqref{eq:elliptic-input-majorant}. Hence
\begin{equation}\label{eq:elliptic-input-supremum}
 \sup_{z\in\mathbb{C}}\bigl\{2U_{S,c}(z)-Q_{v,c,a}(z)\bigr\}
 =\log S-1+\left(1-\frac vS\right)|u|^2.
\end{equation}

Finally, if $v=S$, then $a=0$ and the two quadratic terms on the
right-hand side of \eqref{eq:elliptic-input-majorant} cancel.
The supremum is therefore $\log S-1$, and the set of maximizers
is exactly $E_{S,c}$. This proves \eqref{eq:elliptic-input-rate}.
\end{proof}
Now let $|c_0|,|c_1|<S$, take $p_N$ from Theorem~\ref{thm:main}, and use
the scalar $A_N$ in \eqref{eq:main-projective-normalization}.  Set
\begin{equation}\label{eq:normalized-heat-pair}
 \widehat p_N=A_N^{-1}p_N,\qquad
 \widehat q_N=e^{-(c_1-c_0)\partial_z^2/(2N)}\widehat p_N.
\end{equation}
Multiplication by $A_N^{-1}$ preserves the zeros of each polynomial
and their multiplicities, so its empirical zero measure is unchanged.  For the
shifted norms, choose
\begin{equation}\label{eq:v-choice}
 \max(|c_0|,|c_1|)<v<S.
\end{equation}

\begin{corollary}[Gaussian norm asymptotics after heat flow]
\label{prop:shifted-norms}
Let $\widehat {p}_N$ and $\widehat {q}_N$ be as in
\eqref{eq:normalized-heat-pair}, and let $v$ satisfy
\eqref{eq:v-choice}. For every $u\in\mathbb {D}$, set
$a=(S-v)u/\sqrt S$. Then, one has
\begin{equation}\label{eq:shifted-norm-rate}
 \lim\limits_{N\to\infty}\frac1{N}\log
 \int\limits_{\mathbb {C}}|\widehat q_N(z)|^2\,d\gamma_{N;v,c_1,a}(z)
 =\log S-1+\left(1-\frac vS\right)|u|^2.
\end{equation}
At $v=S$ and $a=0$, we have
\begin{equation}\label{eq:global-norm-rate}
 \lim_{N\to\infty}\frac1N\log
 \int_{\mathbb C}|\widehat q_N(z)|^2\,d\gamma_{N;S,c_1,0}(z)
 =\log S-1.
\end{equation}
\end{corollary}

\begin{proof}
By Proposition~\ref{prop:transfer}, for every
$v>\max(|c_0|,|c_1|)$ and $a\in\C$,
\begin{equation*}
 \int_{\mathbb{C}}|\widehat q_N(z)|^2\,d\gamma_{N;v,c_1,a}(z)
 =
 \int\limits_{\mathbb{C}}|\widehat {p}_N(z)|^2\,d\gamma_{N;v,c_0,a}(z).
\end{equation*}
Since $\nu_{p_N}$ converge weakly to
$\mu_{S,c_0}$, by Proposition~\ref{prop:elliptic-input-rate} with
$c=c_0$, we get \eqref{eq:shifted-norm-rate} upon taking
$a=(S-v)u/\sqrt S$. The same identity holds at $v=S$ because
$\max(|c_0|,|c_1|)<S$. Taking $v=S$ and $a=0$ and applying
the endpoint formula in Proposition~\ref{prop:elliptic-input-rate}
gives \eqref{eq:global-norm-rate}.
\end{proof}
The right-hand side of \eqref{eq:elliptic-input-rate} does not
depend on $c$.  Applying Proposition \ref{prop:elliptic-input-rate} with elliptic parameter $c_1$
therefore gives exactly the rates in
\eqref{eq:shifted-norm-rate}--\eqref{eq:global-norm-rate}.
Consequently, the heat-evolved polynomials have the same limiting Gaussian
norm rates, for this family of shifted weights, as scalar-normalized
polynomials whose zero measures converge to $\mu_{S,c_1}$.  To turn this
identity into convergence of zero measures, we now use the contact
geometry of the limiting potential.

\subsection{Recovering the limiting measure}
\label{sec:measure-recovery}

\begin{theorem}[Identification of the limiting zero measure from Gaussian integrals]
\label{thm:projective-rigidity}
Let $P_N$ be a polynomial of degree $N$, and set
$w_N=N^{-1}\log\big|P_N\big|$. Let $\mu$ be a compactly supported probability
measure on $\mathbb {C}$ with continuous logarithmic potential $U=U_\mu$.
Let $\Omega\subset\C$ be a bounded open set with $\mu(\Omega)=1$,
and let $V\colon\mathbb {C}\to\mathbb {R}$ be continuous with $V=U$ on $\Omega$.

Suppose that, for every compact set $K\subset\C$,
\begin{equation}\label{eq:abstract-obstacle-bound}
 \limsup_{N\to\infty}\sup_{z\in K}\bigl(w_N(z)-V(z)\bigr)\le 0,
 \qquad
 w_N(z)\le C+\log(1+|z|),
\end{equation}
where the second inequality holds for all $N$ and $z\in\mathbb {C}$, with
the same constant $C$.

Assume that there is a dense set $D\subset\Omega$ such that, for
each $x\in D$, there is a real quadratic polynomial $Q_x$ on
$\mathbb {C}\simeq\mathbb {R}^2$ with positive definite quadratic part satisfying
the following two conditions:
\begin{enumerate}[label=\textnormal{(\alph*)}]
\item The function $2V-Q_x$ attains its global maximum uniquely at $x$.
\item The weighted integrals satisfy
\begin{equation}\label{eq:abstract-norm-rate}
 \lim_{N\to\infty}\frac1{N}\log
 \int\limits_{\mathbb {C}} |P_N(z)|^2 e^{-NQ_x(z)}d A(z)
 =2U(x)-Q_x(x).
\end{equation}
\end{enumerate}
Then, one has
\begin{equation}\label{eq:abstract-potential-convergence}
 w_N\longrightarrow U \quad\text{in }L^1_{\mathrm{loc}}(\mathbb{C}),
 \qquad
 \nu_{P_N} \wto \mu.
\end{equation}
\end{theorem}

\begin{proof}
Observe that $w_N$ ($N\ge 1$) are subharmonic and locally uniformly bounded
above. By the compactness theorem for subharmonic functions, every
subsequence has a further subsequence along which either $w_N$
tends to $-\infty$ locally uniformly or $w_N$ converges in
$L^1_{\mathrm{loc}}(\mathbb {C})$ to a subharmonic function $W$.
The first alternative is impossible. Indeed, for any fixed $x\in D$,
Lemma~\ref{lem:gaussian-upper-rate} would then give a limit of $-\infty$ on the left-hand
side of \eqref{eq:abstract-norm-rate}, whereas the right-hand side
is finite.

Fix a subsequence along which $w_N\to W$ in $L^1_{\mathrm{loc}}(\mathbb {C})$.
The bounds in \eqref{eq:abstract-obstacle-bound} pass to $W$ almost
everywhere. Since their right-hand sides are continuous, the submean
inequality gives, for every $z\in\mathbb {C}$,
\begin{equation*}
 W(z)\le V(z),
 \qquad
 W(z)\le C+\log(1+|z|).
\end{equation*}
Fix $x\in D$. Applying Lemma~\ref{lem:gaussian-upper-rate} along this subsequence and using
\eqref{eq:abstract-norm-rate}, we obtain
\begin{equation}
 2U(x)-Q_x(x)
 \le \sup_{\mathbb {C}}(2W-Q_x)
 \le \sup_{\mathbb {C}}(2V-Q_x)
 =2U(x)-Q_x(x).
\end{equation}
The last equality follows from \textnormal{(a)} and $V(x)=U(x)$.

The function $2W-Q_x$ is upper semicontinuous and tends to $-\infty$
as $|z|\to\infty$, by the logarithmic bound on $W$ and the positive
definiteness of the quadratic part of $Q_x$. It therefore attains
its maximum at some $y\in\mathbb {C}$. Since $W\le V$ and the two suprema
are equal, $y$ also maximizes $2V-Q_x$, and $W(y)=V(y)$.
By \textnormal{(a)}, $y=x$. Thus $W(x)=U(x)$ for every $x\in D$.

For any $z\in\Omega$, choose $x_j\in D$ with $x_j\to z$. From the upper
semicontinuity of $W$ and continuity of $U$, we obtain
\begin{equation*}
 W(z)\ge\limsup_{j\to\infty}W(x_j)
      =\lim_{j\to\infty}U(x_j)=U(z).
\end{equation*}
The reverse inequality follows from $W\le V=U$ on $\Omega$.
Hence $W=U$ throughout $\Omega$.

It remains to identify $W$ on the whole plane. Since
$\nu_{P_N}=(2\pi)^{-1}\Delta w_N$, local $L^1$ convergence implies
that, along the chosen subsequence, $\nu_{P_N}$ converges vaguely
to the positive measure $\nu=(2\pi)^{-1}\Delta W$. The equality
$W=U$ on $\Omega$ gives $\nu|_\Omega=\mu|_\Omega$, so
$\nu(\Omega)=1$. As a vague limit of probability measures, $\nu$ has total mass at most
one. Since $\nu(\Omega)=\mu(\Omega)=1$, both measures are concentrated
on $\Omega$. They agree there, so $\nu=\mu$. Vague convergence to the
probability measure $\mu$ therefore gives
$\nu_{P_N}\wto\mu$ along the chosen subsequence.

Finally, $\Delta(W-U)=2\pi(\nu-\mu)=0$ on $\mathbb{C}$ in the sense of
distributions. By Weyl's lemma, $W-U$ has a harmonic representative.
This representative vanishes on the open set $\Omega\ne \emptyset$,
so it vanishes on $\mathbb{C}$ by unique continuation. Thus $W=U$ in
$L^1_{\mathrm{loc}}(\mathbb {C})$. Every subsequence has a further
subsequence with these same two limits, which proves
\eqref{eq:abstract-potential-convergence}.
\end{proof}

For clarity, the full Mehler kernel in our normalization is
\begin{equation}\label{eq:mehler-planar-full}
 \sum_{k=0}^{\infty}
 \frac{|h_{k,c,N}(z)|^2}{k!(S/N)^k}
 =\frac{S}{\sqrt{S^2-|c|^2}}\exp\!\bigl(NQ_{S,c,0}(z)\bigr),
 \qquad |c|<S.
\end{equation}
It is the scaled form of \cite[Lemma~3.3]{Assiotis2026}.
Expand $P=\sum_{k=0}^N a_kh_{k,c,N}$.  Lemma~\ref{lem:orthog} and
Cauchy--Schwarz give
\[
 |P(z)|^2\le
 \left(\sum_{k=0}^N|a_k|^2k!(S/N)^k\right)
 \left(\sum_{k=0}^N\frac{|h_{k,c,N}(z)|^2}{k!(S/N)^k}\right).
\]
The first factor is $\|P\|_{L^2(\gamma_{N;S,c,0})}^2$, and the second is at
most \eqref{eq:mehler-planar-full}.  Thus we obtain the evaluation inequality
\begin{equation}\label{eq:eval-planar}
 |P(z)|^2\le \|P\|_{L^2(\gamma_{N;S,c,0})}^2
 \frac{S}{\sqrt{S^2-|c|^2}}e^{NQ_{S,c,0}(z)}
\end{equation}
for every polynomial $P$ of degree at most $N$.

\begin{proposition}[Convergence of the zero measures in the elliptic regime]
\label{prop:planar-convergence}
Fix $S>0$ and $c_0\in\C$ with $|c_0|<S$. Let $p_N$ be monic
polynomials of degree $N$ with $\nu_{p_N}$ converges
weakly to $\mu_{S,c_0}$. Define $q_{N,c}$ and $\widehat q_{N,c}$
by \eqref{eq:qnc} and \eqref{eq:main-projective-normalization}.
Then, for every compact set $K\subset\{c\in\mathbb {C}:|c|<S\}$ and every
compact set $B\subset\mathbb{C}$, one has
\begin{equation*}
     \sup_{c\in K}\left[
 d_{BL}\bigl(\nu_{q_{N,c}},\mu_{S,c}\bigr)
 +\left\|\frac1{N}\log|\widehat q_{N,c}|-U_{S,c}\right\|_{L^1(B)}
 \right]\longrightarrow 0.
\end{equation*}

\end{proposition}

\begin{proof}
Fix $K$ and $B$ as in the statement. By compactness of $K$, it
suffices to consider an arbitrary subsequence along which
$c_N\in K$ converges to some $c_*\in K$ and to show that both
terms in the display tend to zero along that subsequence. We write
$ P_N=\widehat q_{N,c_N},
 \qquad w_N=\frac1N\log|P_N|.
$

We first verify the two upper bounds in
\eqref{eq:abstract-obstacle-bound}. By the exact identity
\eqref{eq:transfer},
\begin{equation*}
 \int_{\mathbb{C}} |P_N|^2\dd\gamma_{N;S,c_N,0}
 =\int_{\mathbb {C} }|\widehat p_N|^2d\gamma_{N;S,c_0,0}.
\end{equation*}
By Proposition~\ref{prop:elliptic-input-rate}, the logarithm of the
right-hand side, divided by $N$, tends to $\log S-1$.
Applying \eqref{eq:eval-planar} and using the fact that
$S/\sqrt{S^2-|c_N|^2}$ is bounded on $K$, we obtain
\begin{equation}\label{eq:projective-obstacle}
 w_N(z)\le V_{S,c_N}(z)+o(1),
 \qquad z\in\mathbb{C},
\end{equation}
where the error is independent of $z$. The coefficients of
$V_{S,c_N}$ converge to those of $V_{S,c_*}$, so
$w_N\le V_{S,c_*}+o(1)$ locally uniformly on $\C$. Moreover,
\eqref{eq:heated-projective-growth}, applied with $\tau=c_N-c_0$,
one has
$$
 w_N(z)\le C_K+\log(1+|z|),
 \qquad z\in\mathbb{C},
$$
with $C_K$ independent of $N$.

Choose $v$ such that
$$
 \max\bigl\{|c_0|,\sup_{c\in K}|c|\bigr\}<v<S.
$$
Fix $u\in\D$, we set $a=(S-v)u/\sqrt S$, and we write
$$
 Q_N=Q_{v,c_N,a},\qquad Q_*=Q_{v,c_*,a},\qquad
 \ell=\log S-1+\left(1-\frac vS\right)|u|^2.
$$
By \eqref{eq:transfer}, the integral of $|P_N|^2$ against
$\gamma_{N;v,c_N,a}$ equals the integral of $|\widehat p_N|^2$
against $\gamma_{N;v,c_0,a}$. Proposition~\ref{prop:elliptic-input-rate}
gives the limit for the latter integral. Since the Gaussian
normalizing factor $N/(\pi\sqrt{v^2-|c_N|^2})$ has logarithm $o(N)$,
we obtain
$$
 \frac1N\log\int\limits_{\mathbb{C}} |P_N(z)|^2e^{-NQ_N(z)}\dd A(z)
 \longrightarrow \ell.
$$

We claim that the same limit holds with $Q_*$ in place of $Q_N$.
There are constants $\eta>0$ and $b<\infty$, independent of $N$,
such that both $Q_N(z)$ and $Q_*(z)$ are bounded below by
$\eta|z|^2-b$. Together with the global bound on $w_N$, this gives,
for all sufficiently large $R$ and for $Q=Q_N$ or $Q=Q_*$, we have
$$
 \int_{|z|>R}|P_N(z)|^2e^{-NQ(z)}\dd A(z)
 \le \int_{|z|>R}e^{-N\eta|z|^2/2}\dd A(z)
 =\frac{2\pi}{N\eta}e^{-N\eta R^2/2}.
$$
Fix $R$ so large that $-\eta R^2/2<\ell$. The integral with weight
$Q_N$ restricted to $|z|\le R$ then still has logarithmic rate
$\ell$. On this disk,
$\delta_N=\sup_{|z|\le R}|Q_N(z)-Q_*(z)|\to0$. Replacing $Q_N$
by $Q_*$ changes the logarithm of the restricted integral, divided
by $N$, by at most $\delta_N$. Adding back the tail for $Q_*$
proves the claim.

Set $x=L_{S,c_*}(u)$. As shown in the proof of
Proposition~\ref{prop:elliptic-input-rate}, the function
$2V_{S,c_*}-Q_*$ has its unique global maximum at $x$, and its
value there is $\ell$. As $u$ ranges over $\mathbb D$, these points fill
$\Omega=\operatorname{int}E_{S,c_*}$. On $\Omega$ we have
$V_{S,c_*}=U_{S,c_*}$, and $\mu_{S,c_*}(\Omega)=1$ because the
boundary of the ellipse has zero area. Therefore, by Theorem~\ref{thm:projective-rigidity}, we have
$$
 w_N\longrightarrow U_{S,c_*}\quad\text{in }L^1_{loc}(\mathbb {C }),
 \qquad
 \nu_{q_{N,c_N}}=\nu_{P_N}\wto\mu_{S,c_*}.
$$

Finally, $\mu_{S,c_N}\wto\mu_{S,c_*}$ because these measures are
the images of normalized area measure on $\D$ under
$L_{S,c_N}$, and $L_{S,c_N}\to L_{S,c_*}$ uniformly on $\D$.
Their supports lie in a common disk, so Lemma~\ref{lem:l1-pot}
also gives $U_{S,c_N}\to U_{S,c_*}$ in $L^1_{loc}(\mathbb {C })$.
The triangle inequality in $d_{BL}$ and in $L^1(B)$ now
gives the two asserted limits along the chosen subsequence. This
proves uniform convergence on $K$.
\end{proof}

\section{Hermite extremality and boundary rigidity}
\label{sec:boundary-rigidity}

We formulate the boundary argument of
\cite[Sections~10--11]{Assiotis2026} as a deterministic Gaussian norm criterion
for polynomials with arbitrary complex zeros.  In the terminology of weighted
extremal theory \cite[Chapter~III]{SaffTotik2024}, the weight is
$w_R(x)=e^{-x^2/(4R)}$, the extremal norm condition is
$\|w_R^NQ_N\|_{L^2(\mathbb R)}^{1/N}\to\sqrt{R/e}$, and the weighted equilibrium
measure is $\mathsf{sc}_R$.  The proof below derives confinement and zero-measure
convergence directly.  The Hermite, Mehler, and Chebyshev formulas are recorded
in the required normalizations; see \cite{Szego1975}.

For later use, we write
$$
 K_R=[-2\sqrt R,2\sqrt R],
 \qquad
 d\alpha_R(x)=\frac{\1_{K_R}(x)}{\pi\sqrt{4R-x^2}}d x
$$
for the equilibrium (arcsine) probability measure of $K_R$.  Its logarithmic
capacity is $\sqrt R$.  Thus
\begin{equation}\label{eq:gK}
 g_R(z):=U_{\alpha_R}(z)-\frac12\log R
\end{equation}
is nonnegative, proper, and vanishes precisely on $K_R$.

\begin{theorem}[Semicircle limit for asymptotically extremal polynomials]
\label{thm:hermite-rigidity}
Fix $R>0$. For each $N$, let $Q_N\in\mathbb {C}[z]$ be monic of degree $N$,
and let $\nu_{Q_N}$ be its empirical zero measure. Suppose that
\begin{equation}\label{eq:hermite-extremal}
 \lim\limits_{N\to\infty}\frac{1}{N}\log
 \int\limits_{\mathbb R}|Q_N(x)|^2 d\gamma^{\mathbb R}_{N;R,0}(x)
 =\log R-1.
\end{equation}
Then
\begin{align}
 \int_{\mathbb{C}}g_R(z)\dd\nu_{Q_N}(z)&\longrightarrow 0,
 \label{eq:hermite-green-conv}\\
 \nu_{Q_N}\wto\mathsf{sc}_R,
 \qquad
 U_{\nu_{Q_N}}&\longrightarrow U_{\mathsf{sc}_R}
 \quad\text{in }L^1_{loc}(\mathbb{C}).
 \label{eq:hermite-zero-conv}
\end{align}
Moreover, for every $1\le p<2$,
$$
 G_{\nu_{Q_N}}\longrightarrow G_{\mathsf{sc}_R}
 \quad\text{in }L^p_{loc}(\mathbb {C}).
$$
\end{theorem}

\begin{proof}
We write $\nu_N=\nu_{Q_N}$ and observe that
$U_{\nu_N}=N^{-1}\log|Q_N|$ because $Q_N$ is monic. The monic Hermite polynomials
$h_{k,R,N}$ are orthogonal in $L^2(\gamma^{\mathbb R}_{N;R,0})$, with
squared norms $k!(R/N)^k$. Set
$$
 K_N(x,x)=\sum_{k=0}^N
 \frac{|h_{k,R,N}(x)|^2}{k!(R/N)^k}.
$$
For $x\in\mathbb R$ and $0<\rho<1$, Mehler's formula gives the following
\begin{equation}\label{eq:mehler-boundary}
 \sum_{k=0}^{\infty}
 \frac{\rho^k|h_{k,R,N}(x)|^2}{k!(R/N)^k}
 =\frac{1}{\sqrt{1-\rho^2}}
   \exp\!\left(\frac{N\rho x^2}{R(1+\rho)}\right).
\end{equation}
For $N\ge2$, take $\rho=1-1/N$. Since $\rho^k\ge\rho^N$ for
$k\le N$ and $\rho/(1+\rho)\le1/2$, we obtain
\begin{equation}\label{eq:kernel-boundary}
 \frac1N\log K_N(x,x)
 \le \frac{x^2}{2R}+O\!\left(\frac{\log N}{N}\right)
 \qquad (x\in K_R).
\end{equation}
Expanding $Q_N$ in the Hermite basis and applying Cauchy--Schwarz, we obtain
$$
 |Q_N(x)|^2\le
 \|Q_N\|_{L^2(\gamma^{\R}_{N;R,0})}^2 K_N(x,x).
$$
Therefore, \eqref{eq:hermite-extremal} and \eqref{eq:kernel-boundary}
give a sequence $\varepsilon_N\downarrow0$ such that, on $K_R$, one has
\begin{equation}\label{eq:sc-upper}
 U_{\nu_N}(x)
 \le \frac{x^2}{4R}+\frac1{2}(\log R-1)+\varepsilon_N
 = U_{\mathsf{sc}_R}(x)+\varepsilon_N.
\end{equation}
The formula for $U_{\sclaw_R}$ on $K_R$ is also verified below.

Put $f_N=U_{\nu_N}-U_{\mathsf{sc}_R}$ on $K_R$. Integrating against
$\alpha_R$ and using $U_{\alpha_R}=\tfrac12\log R$ on $K_R$ gives
\begin{equation}\label{eq:gR-vanish}
 0\le \int_{\mathbb C}g_R d\nu_N
 =\int_{K_R} f_N d\alpha_R
 \le\varepsilon_N.
\end{equation}
Indeed, Fubini's theorem gives
$\int U_{\nu_N} d\alpha_R=\int U_{\alpha_R} d\nu_N$, and likewise
for $\mathsf{sc}_R$. For each zero $z$ of $Q_N$, the function
$x\mapsto\log|x-z|$ is absolutely integrable against $\alpha_R$,
including when $z$ is an endpoint, where the singularity is bounded
in absolute value by a constant times
$t^{-1/2}(1+|\log t|)$ after including the arcsine density.
For $\mathsf{sc}_R$, absolute integrability follows from its bounded
density and compact support.

Equation \eqref{eq:gR-vanish} proves \eqref{eq:hermite-green-conv}.
Since $g_R$ is continuous, vanishes precisely on $K_R$, and tends
to infinity at infinity, $(\nu_N)$ is tight and every weak
subsequential limit is supported on $K_R$. Moreover,
\eqref{eq:sc-upper} and \eqref{eq:gR-vanish} give
$$
 \int_{K_R}|f_N|\dd\alpha_R
 =2\int_{K_R}(f_N)_+\dd\alpha_R-\int_{K_R}f_N\dd\alpha_R
 \le 2\varepsilon_N.
$$

To identify a subsequential limit, let $T_n$ be the Chebyshev
polynomial of the first kind. For $n\ge1$, put
$$
 \widetilde T_n(x)=T_n\!\left(\frac{x}{2\sqrt R}\right),
 \qquad
 U_n(z)=\int_{K_R}\log|z-x|\,\widetilde T_n(x)\dd\alpha_R(x).
$$
The substitution $x=2\sqrt R\cos\theta$ gives
\begin{equation}\label{eq:cheb-potential}
 U_n(x)=-\frac1n\widetilde T_n(x),\qquad x\in K_R.
\end{equation}
For $z\notin K_R$, let
$$
 W=\frac{z+\sqrt{z^2-4R}}{2\sqrt R},
 \qquad |W|>1.
$$
Factoring
$
 z-2\sqrt R\cos\theta
 =\sqrt R\,W(1-e^{i\theta}/W)(1-e^{-i\theta}/W)
$
and taking the $n$th cosine coefficient gives
$U_n(z)=-\Rea(W^{-n})/n$. The same cosine integral on $|W|=1$
gives \eqref{eq:cheb-potential}, including at the endpoints.
Thus $U_n$ is bounded and continuous on $\C$. Taking $n=2$ and
using $d\mathsf{sc}_R=(1-\widetilde T_2)\dd\alpha_R$ gives
$$
 U_{\mathsf{sc}_R}(x)
 =\tfrac12\log R+\tfrac12\widetilde T_2(x)
 =\frac{x^2}{4R}+\tfrac12(\log R-1),
 \qquad x\in K_R,
$$
as used in \eqref{eq:sc-upper}.

Now let $\nu$ be a weak subsequential limit of $\nu_N$.
Since $|\widetilde T_n|\le1$ on $K_R$, Fubini's theorem and the
$L^1(\alpha_R)$ bound on $f_N$ give
$$
 \Big|\int_{\mathbb C}U_nd(\nu_N-\mathsf{sc}_R)\Big|
 =\Big|\int_{K_R}f_N\widetilde T_n d\alpha_R\Big|
 \le 2\varepsilon_N.
$$
Passing to the limit against the bounded continuous function $U_n$
and using \eqref{eq:cheb-potential} on $K_R$, we obtain
$$
 \int\limits_{K_R}\widetilde T_n d\nu
 =\int_{K_R}\widetilde T_nd\mathsf{sc}_R,\qquad n\ge1.$$
The equality also holds for $n=0$ because both measures have mass
one. The Chebyshev polynomials span the polynomials, which are dense
in $C(K_R)$. Hence $\nu=\mathsf{sc}_R$. This identifies every weak
subsequential limit and proves $\nu_N\wto\mathsf{sc}_R$ as $N\to \infty$.

Finally, since $\alpha_R$ has compact support,
$$
 g_R(z)=\log|z|-\tfrac1{2}\log R+o(1)
 \qquad (|z|\to\infty).
$$
In particular, $\log(1+|z|)\le2g_R(z)$ outside a sufficiently
large disk. Equation \eqref{eq:gR-vanish} therefore gives
logarithmic tightness of $(\nu_N)$. Lemma~\ref{lem:l1-pot} yields
the asserted local $L^1$ convergence of the logarithmic potentials,
and Lemma~\ref{lem:cauchy-lp} gives the local $L^p$ convergence
of the Cauchy transforms for $1\le p<2$.
\end{proof}
\begin{corollary}[A finite-degree bound for the zeros]
\label{cor:norm-excess}
Fix $R>0$. Let $Q_N\in\mathbb{C}[z]$ be monic of degree $N\ge   1$, and set
$$
 \Delta_N=\frac{1}{N}\log
 \frac{\|Q_N\|_{L^2(\gamma^{\mathbb{R}}_{N;R,0})}^2}{N!(R/N)^N}.
$$
Then $\Delta_N\ge 0$, and
\begin{equation}\label{eq:norm-excess-confinement}
 0 \le \int\limits_{\mathbb C}g_R(z)d\nu_{Q_N}(z)
 \le \frac{\Delta_N}{2}
      +\frac{\log 2}{2N}+\frac{1}{24N^2}.
\end{equation}
Moreover, for a sequence of monic polynomials $Q_N$ of degree $N$,
the norm condition \eqref{eq:hermite-extremal} is equivalent to
$\Delta_N\to   0$. It is also equivalent to the one-sided bound
$$
 \limsup_{N\to\infty}\frac1N
 \log\|Q_N\|_{L^2(\gamma^{\mathbb R}_{N;R,0})}^2\le\log R-1.
$$
\end{corollary}

\begin{proof}
Write $M_N=\|Q_N\|_{L^2(\gamma^{\mathbb R}_{N;R,0})}^2$.
Since $Q_N$ and $h_{N,R,N}$ are both monic of degree $N$,
their difference has degree at most $N-1$ and is orthogonal to
$h_{N,R,N}$. Hence
$$
 M_N\ge\|h_{N,R,N}\|_{L^2(\gamma^{\mathbb R}_{N;R,0})}^2
     =N!(R/N)^N,
$$
which proves $\Delta_N\ge0$.

By monicity and the definition of $g_R$, interchanging the two
integrals as in \eqref{eq:gR-vanish} gives
$$
 \int_{\C}g_R\dd\nu_{Q_N}
 =\frac1N\int_{K_R}\log|Q_N(x)|\, d\alpha_R(x)
  -\frac12\log R.
$$
To estimate this average, restrict the Gaussian integral defining
$M_N$ to $K_R$ and substitute $x=2\sqrt R\cos\theta$. By
\eqref{eq:real-gauss}, we have
$$
 M_N\ge\sqrt{2\pi N}
 \int\limits_0^\pi |Q_N(2\sqrt R\cos\theta)|^2
       e^{-2N\cos^2\theta}\sin\theta\,\frac{d\theta}{\pi}.
$$
Under this substitution, $d\theta/\pi$ maps to $d\alpha_R$.
Applying Jensen's inequality to the logarithm and using
$$
 \int_0^\pi\cos^2\theta\,\frac{\dd\theta}{\pi}=\frac12,
 \qquad
 \int_0^\pi\log(\sin\theta)\,\frac{\dd\theta}{\pi}=-\log 2,
$$
we obtain
$$
 \log M_N
 \ge 2\int_{K_R}\log|Q_N(x)|\dd\alpha_R(x)
       -N+\frac12\log\!\left(\frac{\pi N}{2}\right).
$$
Combining the last two bounds with the definition of $\Delta_N$
yields
$$
 2N\int_{\C}g_R \,d\nu_{Q_N}
 \le N\Delta_N+\log(N!)-N\log N+N
      -\frac12\log\!\left(\frac{\pi N}{2}\right).
$$
Using Stirling's formula gives
$$
 \log(N!)=N\log N-N+\tfrac12\log(2\pi N)+r_N,
 \qquad 0<r_N<\frac1{12N}.
$$
Thus the right-hand side is $N\Delta_N+\log 2+r_N$.
Dividing by $2N$ and recalling that $g_R\ge0$ proves
\eqref{eq:norm-excess-confinement}.

Finally, we have
$$
 \frac1{N}\log M_N
 =\frac1{N}\log\Bigl(N!(R/N)^N\Bigr)+\Delta_N,
 \qquad
 \frac1{N}\log\Bigl(N!(R/N)^N\Bigr)\longrightarrow\log R-1.
$$
Since $\Delta_N\ge0$, the stated equivalences follow.
\end{proof}

\section{Semicircle collapse and proof of the main theorem}
\label{sec:collapse}

We begin with a criterion that requires only one Gaussian norm asymptotic and
allows the target variance to move with $N$.

\begin{proposition}[A Gaussian norm criterion for the semicircle law]
\label{prop:one-norm-collapse}
Let $(R_N)$ satisfy $0<r_-\le R_N\le r_+<\infty$, and let
$d_N\in\C$ satisfy $|d_N|<R_N$. For each $N$, let $p_N$ be a
monic polynomial of degree $N$ and define
\begin{equation}\label{eq:moving-real-heat}
 q_N=\exp\!\left(-\frac{R_N-d_N}{2N}\partial_z^2\right)p_N.
\end{equation}
Suppose that
\begin{equation}\label{eq:one-norm-condition}
 \frac{1}{N}\log\int_{\C}|p_N(z)|^2 \, d\gamma_{N;R_N,d_N,0}(z)
 -\log R_N\longrightarrow -1.
\end{equation}
Then, we have
\begin{equation}\label{eq:moving-strong-collapse}
 d_{BL}(\nu_{q_N},\mathsf{sc}_{R_N})
 +\int_{\mathbb{C}}g_{R_N}(z) \, d\nu_{q_N}(z)\longrightarrow 0.
\end{equation}
Moreover, for every compact set $B\subset\mathbb{C}$ and every $1\le p<2$, one has
\begin{equation}\label{eq:moving-potential-cauchy}
 \|U_{\nu_{q_N}}-U_{\mathsf{sc}_{R_N}}\|_{L^1(B)}
 +\|G_{\nu_{q_N}}-G_{\mathsf{sc}_{R_N}}\|_{L^p(B)}
 \longrightarrow 0 \qquad \text{ as } N\to\infty.
\end{equation}
\end{proposition}

\begin{proof}
Put $t_N=\sqrt{R_N}$ and $P_N(y)=t_N^{-N}q_N(t_Ny)$.
The heat operator preserves the leading coefficient, so both $q_N$
and $P_N$ are monic of degree $N$. By the change of variables
$x=t_Ny$ in the real Gaussian integral and the transfer identity
\eqref{eq:deg-transfer},
$$
 \int_{\mathbb{R}}|P_N(y)|^2\, d\gamma^{\mathbb{R}}_{N;1,0}(y)
 =R_N^{-N}\int_{\mathbb{R}}|q_N(x)|^2 \, d\gamma^{\mathbb{R}}_{N;R_N,0}(x)
 =R_N^{-N}\int\limits_{\mathbb C}|p_N(z)|^2\, d\gamma_{N;R_N,d_N,0}(z).
$$
Taking logarithms, dividing by $N$, and using
\eqref{eq:one-norm-condition}, we obtain
$$
 \frac1N\log\int_{\R}|P_N(y)|^2\, d\gamma^{\mathbb R}_{N;1,0}(y)
 \longrightarrow -1.
$$
Thus Theorem~\ref{thm:hermite-rigidity} applies to $P_N$ with $R=1$.

Let $T_N(y)=t_Ny$. The zeros of $q_N$ are the images under $T_N$
of the zeros of $P_N$, with the same multiplicities. Hence
$$
 \nu_{q_N}=(T_N)_\#\nu_{P_N},
 \qquad
 \mathsf{sc}_{R_N}=(T_N)_\#\mathsf{sc}_1.
$$
By the definition of the bounded--Lipschitz metric, we have
$$
 d_{BL}(\nu_{q_N},\mathsf{sc}_{R_N})
 \le \max\{1,t_N\}\,d_{BL}(\nu_{P_N},\mathsf{sc}_1)
 \longrightarrow 0,
$$
since $t_N\le\sqrt{r_+}$. Also, $g_{R_N}(t_Ny)=g_1(y)$, so
$$
 \int\limits_{\mathbb C}g_{R_N}\, d\nu_{q_N}
 =\int\limits_{\mathbb C}g_1\, d\nu_{P_N}\longrightarrow 0.
$$
This proves \eqref{eq:moving-strong-collapse}.

For the potential and Cauchy transform, dilation gives
$$
 U_{(T_N)_\#\rho}(t_Ny)=\log t_N+U_\rho(y),
 \qquad
 G_{(T_N)_\#\rho}(t_Ny)=t_N^{-1}G_\rho(y)
$$
almost everywhere for either $\rho=\nu_{P_N}$ or $\rho=\mathsf{sc}_1$.
The additive constants cancel when the potentials are subtracted.
Writing $B/t_N=\{y:t_Ny\in B\}$ and changing variables in planar
area measure, we obtain
\begin{align*}
 \|U_{\nu_{q_N}}-U_{\mathsf{sc}_{R_N}}\|_{L^1(B)}
 &=t_N^2
   \|U_{\nu_{P_N}}-U_{\mathsf{sc}_1}\|_{L^1(B/t_N)},\\
 \|G_{\nu_{q_N}}-G_{\mathsf{sc}_{R_N}}\|_{L^p(B)}
 &=t_N^{2/p-1}
   \|G_{\nu_{P_N}}-G_{\mathsf{sc}_1}\|_{L^p(B/t_N)}.
\end{align*}
Since $\sqrt{r_-}\le t_N\le\sqrt{r_+}$, the sets $B/t_N$ lie in
a common compact disk and both prefactors are bounded. The local
convergence in Theorem~\ref{thm:hermite-rigidity} on that disk
therefore gives \eqref{eq:moving-potential-cauchy}.
\end{proof}
The elliptic hypothesis verifies the one-norm condition even when the real
target variances approach the covariance boundary from below.

\begin{proposition}[Gaussian norm asymptotics for an elliptic limiting law]
\label{prop:moving-elliptic-collapse}
Fix $S>0$, let $d_N\to d$ in $\mathbb C$, with $|d|<S$, and let
$R_N>0$ converge to $R \ge S$. Let $p_N$ be monic polynomials of
degree $N$ such that $\nu_{p_N}\wto\mu_{S,d}$, and suppose that
$(\nu_{p_N})_{N\ge 1}$ is logarithmically tight. Then
$$
 \frac1N\log\int_{\C}|p_N(z)|^2\, d\gamma_{N;R_N,d_N,0}(z)
 =\log R_N-1+o(1).
$$
Consequently, the polynomials $q_N$ defined by
\eqref{eq:moving-real-heat} satisfy \eqref{eq:moving-strong-collapse}
and \eqref{eq:moving-potential-cauchy}.
\end{proposition}

\begin{proof}
Since $R_N-|d_N|\to R-|d|>0$, the Gaussian measure
$\gamma_{N;R_N,d_N,0}$ is well defined for all sufficiently large
$N$. Set $Q_N=Q_{R_N,d_N,0}$ and $Q=Q_{R,d,0}$. The coefficients
of $Q_N$ converge to those of $Q$. Moreover,
$$
 Q_N(z)\ge \frac{|z|^2}{R_N+|d_N|},
$$
so $Q_N(z)\ge a|z|^2$ for some $a>0$ independent of $N$ for all
sufficiently large $N$.

The potential $U_{S,d}$ is continuous. By weak convergence,
logarithmic tightness, and the uniform form of
Proposition~\ref{prop:laplace}, we have
$$
 \frac1{N}\log\int_{\mathbb{C}}|p_N(z)|^2\,d\gamma_{N;R_N,d_N,0}(z)
 =\sup_{z\in\mathbb{C}}\bigl\{2U_{S,d}(z)-Q_N(z)\bigr\}+o(1).
$$
Here the Gaussian normalizing factor
$N/(\pi\sqrt{R_N^2-|d_N|^2})$ has logarithm $o(N)$.
Since $U_{S,d}(z)=\log|z|+o(1)$ at infinity, the common quadratic
lower bound on $Q_N$ places all maximizers in a fixed disk for
large $N$. On that disk $Q_N\to Q$ uniformly. Hence the supremum
converges to
$$
 \sup_{z\in\mathbb{C}}\bigl\{2U_{S,d}(z)-Q_{R,d,0}(z)\bigr\}.
$$

To evaluate this supremum, use $R\ge S$.
Lemma~\ref{lem:confocal} gives $U_{S,d}\le U_{R,d}$ on $\mathbb{C}$,
with equality on $\partial E_{R,d}$. By
Proposition~\ref{prop:obstacle}, one has
$$
 2U_{R,d}(z)-Q_{R,d,0}(z)\le\log R-1,
$$
with equality on $E_{R,d}$. Thus
$2U_{S,d}-Q_{R,d,0}$ is bounded above by $\log R-1$ and attains
that value at every point of $\partial E_{R,d}$. The Gaussian
norm limit is therefore $\log R-1$.

Since $\log R_N\to\log R$, this proves
\eqref{eq:one-norm-condition}. Also, $R_N\to R>0$ ensures that
$R_N$ is bounded above and bounded away from zero for all
sufficiently large $N$. Proposition~\ref{prop:one-norm-collapse}
now gives both conclusions for $q_N$.
\end{proof}

\begin{proof}[Proof of Theorem~\ref{thm:main}]
Fix a compact set $B\subset\mathbb C$ and $1\le p<2$. Since $q_{N,c}$
is monic of degree $N$, we have
$$
 \frac1{N}\log|q_{N,c}|=U_{\nu_{q_{N,c}}},
 \qquad
 \frac{q_{N,c}'}{Nq_{N,c}}=G_{\nu_{q_{N,c}}}
$$
almost everywhere on $\mathbb C$.

For part~\textnormal{(i)}, Proposition~\ref{prop:planar-convergence}
gives \eqref{eq:uniform-planar}. To prove
\eqref{eq:uniform-planar-cauchy}, let $K$ be a compact subset of
$\{|c|<S\}$ and consider a sequence $c_N\in K$ converging to
$c_*\in K$. By \eqref{eq:uniform-planar} and the weak continuity
of $c\mapsto\mu_{S,c}$, both $\nu_{q_{N,c_N}}$ and $\mu_{S,c_N}$
converge weakly to $\mu_{S,c_*}$. Lemma~\ref{lem:cauchy-lp}
therefore gives
$$
 \|G_{\nu_{q_{N,c_N}}}-G_{\mu_{S,c_N}}\|_{L^p(B)}
 \longrightarrow 0.
$$
Since every sequence in $K$ has a convergent subsequence, this
proves \eqref{eq:uniform-planar-cauchy} uniformly on $K$.

For part~\textnormal{(ii)}, assume that $(\nu_{p_N})$ is
logarithmically tight. Proposition~\ref{prop:scalar-defect}, applied
with the cutoff $R_0$ in \eqref{eq:main-projective-normalization},
gives
\begin{equation}\label{eq:projective-scalar-small}
 \frac{1}{N}\log A_N
 =\int_{|z|>R_0}\log(1+|z|)\, d\nu_{p_N}(z)
 \longrightarrow 0.
\end{equation}
Since $q_{N,c}=A_N\widehat q_{N,c}$, the difference between their
normalized logarithms is the constant $N^{-1}\log A_N$, independent
of $c$. Thus part~\textnormal{(i)} also gives
\eqref{eq:phase-diagram} and \eqref{eq:phase-diagram-cauchy}
uniformly on compact subsets of $\{|c|<S\}$.

Now consider a sequence $c_N\to c_*$ with $R=|c_*|\ge S$.
Since $c_*\ne 0$, we may write
$$
 c_*=Re^{2i\theta},\qquad
 c_N=R_Ne^{2i\theta_N},\qquad
 R_N=|c_N|\to R,\qquad \theta_N\to\theta
$$
for $N$ sufficiently large, by choosing a continuous argument
near $c_*$. We set
$$
 \widetilde p_N(\zeta)=e^{-iN\theta_N}p_N(e^{i\theta_N}\zeta),
 \qquad d_N=e^{-2i\theta_N}c_0,\qquad d=e^{-2i\theta}c_0.
$$
The polynomial $\widetilde p_N$ is monic, and its zeros are those
of $p_N$ rotated through $-\theta_N$. Since these rotations converge
uniformly on compact sets and $(\nu_{p_N})$ is tight, we have
$$
 \nu_{\widetilde p_N}\wto
 (z\mapsto e^{-i\theta}z)_\#\mu_{S,c_0}=\mu_{S,d}.
$$
The last equality follows from the disk representation of the
elliptic law. Rotations also preserve $|z|$, so the rotated zero
measures remain logarithmically tight.

Conjugating the heat operator by the same rotation gives
\begin{equation}\label{eq:moving-rotation}
 e^{-iN\theta_N}q_{N,c_N}(e^{i\theta_N}\zeta)
 =\exp\!\left(-\frac{R_N-d_N}{2N}\partial_\zeta^2\right)
   \widetilde p_N(\zeta).
\end{equation}
Indeed, $e^{-2i\theta_N}(c_N-c_0)=R_N-d_N$. Since
$d_N\to d$, $|d|=|c_0|<S$, and $R_N\to R\ge S$,
Proposition~\ref{prop:moving-elliptic-collapse} applies to
\eqref{eq:moving-rotation}.

Rotating back preserves the bounded--Lipschitz distance and gives
$g_{c_N}(e^{i\theta_N}\zeta)=g_{R_N}(\zeta)$. For the local norm
estimates, apply Proposition~\ref{prop:moving-elliptic-collapse}
on a fixed disk centered at zero containing $B$. This disk contains
$e^{-i\theta_N}B$ for every $N$. Rotations preserve area, and the
Cauchy transform acquires only a factor of modulus one. We obtain
\begin{align}
 d_{\mathrm{BL}}(\nu_{q_{N,c_N}},\mathsf{sc}_{c_N})
 +\int_{\C}g_{c_N}\dd\nu_{q_{N,c_N}}
 &\longrightarrow0,
 \label{eq:rotated-moving-strong}\\
 \|U_{\nu_{q_{N,c_N}}}-U_{\mathsf{sc}_{c_N}}\|_{L^1(B)}
 +\|G_{\nu_{q_{N,c_N}}}-G_{\mathsf{sc}_{c_N}}\|_{L^p(B)}
 &\longrightarrow0.
 \label{eq:rotated-moving-potentials}
\end{align}

If $R>S$, then $\Lambda_{S,c_N}=\mathsf{sc}_{c_N}$ for all sufficiently
large $N$. If $R=S$, the weak continuity of the family in
\eqref{eq:phase-law} gives
$\Lambda_{S,c_N}\wto\mathsf{sc}_{c_*}$. We also have
$\mathsf{sc}_{c_N}\wto\mathsf{sc}_{c_*}$ by the scaling and rotation
formula for the semicircle law. Both sequences of target measures
are supported in a common compact disk. Lemma~\ref{lem:l1-pot}
therefore gives convergence of their potentials to the same limit
in $L^1(B)$, and Lemma~\ref{lem:cauchy-lp} gives convergence of
their Cauchy transforms to the same limit in $L^p(B)$. The triangle
inequality in \eqref{eq:rotated-moving-strong} and
\eqref{eq:rotated-moving-potentials} now gives the assertions with
target $\Lambda_{S,c_N}$, also when $R=S$.

Finally, from any sequence of parameters in a compact set
$K\subset\C$, we may extract a subsequence converging to some
$c_*\in K$. If $|c_*|<S$, choose $r$ with $|c_*|<r<S$. The parameters in the
subsequence eventually lie in $\{|c|\le r\}$, where we have already
proved uniform convergence. If $|c_*|\ge S$, the preceding argument
gives convergence along the subsequence. Were either
\eqref{eq:phase-diagram} or \eqref{eq:phase-diagram-cauchy} to fail
uniformly on $K$, we could choose a sequence of parameters in $K$
along which the corresponding error stays bounded away from zero.
By compactness, this sequence has a convergent subsequence, contradicting
what we have just proved. The same argument applies to a compact set
$K_+\subset\{|c|\ge S\}$. In this case every subsequential limit
satisfies $|c_*|\ge S$, so the Green-function estimate in
\eqref{eq:rotated-moving-strong} gives \eqref{eq:uniform-green-collapse}.
\end{proof}

\begin{proof}[Proof of Corollary~\ref{cor:sobolev-potentials}]
Fix $1\le p<2$. For each compactly supported probability measure
$\rho$ on $\mathbb C$, its logarithmic potential satisfies
$$
 (\partial_x-i\partial_y)U_\rho=G_\rho
 \qquad\text{in the sense of distributions}.
$$
Indeed, $(\partial_x-i\partial_y)\log|z-w|=(z-w)^{-1}$
distributionally. Since $\log|z|$ and $1/z$ belong locally to
$L^p(\mathbb C)$ for $1\le p<2$, integration against $\rho$ gives
$U_\rho\in W^{1,p}_{\mathrm{loc}}(\mathbb C)$ and the displayed identity.

Let $f_{N,c}$ denote the potential difference in
\eqref{eq:planar-sobolev} or \eqref{eq:phase-sobolev}, and let
$\rho_c$ denote the corresponding limiting measure, $\mu_{S,c}$
or $\Lambda_{S,c}$. Since $q_{N,c}$ is monic,
$N^{-1}\log|q_{N,c}|=U_{\nu_{q_{N,c}}}$. Replacing $q_{N,c}$
by $\widehat q_{N,c}=A_N^{-1}q_{N,c}$ subtracts the constant
$N^{-1}\log A_N$. Thus, in both cases, we have
$$
 (\partial_x-i\partial_y)f_{N,c}
 =\frac{q_{N,c}'}{Nq_{N,c}}-G_{\rho_c}
 \qquad\text{almost everywhere on }B.
$$
As $f_{N,c}$ is real-valued, the modulus of the left-hand side
is $|\nabla f_{N,c}|$. Hence \eqref{eq:uniform-planar-cauchy}
in part~\textnormal{(i)} and \eqref{eq:phase-diagram-cauchy}
in part~\textnormal{(ii)} give
$$
 \sup_{c\in K}\|\nabla f_{N,c}\|_{L^p(B)}\longrightarrow 0
$$
for each compact parameter set $K$ in the respective statement.

To control $f_{N,c}$ itself, write
$f_B=|B|^{-1}\int_B f\, d A$. By Poincar\'e's inequality,
$$
 \|f\|_{L^p(B)}
 \le \|f-f_B\|_{L^p(B)}+|B|^{1/p}|f_B|
 \le C_{B,p}\|\nabla f\|_{L^p(B)}
      +|B|^{1/p-1}\|f\|_{L^1(B)}.
$$
Apply this estimate to $f_{N,c}$ and take the supremum over
$c\in K$. The $L^1(B)$ term tends to zero by
\eqref{eq:uniform-planar} or \eqref{eq:phase-diagram}, applied
on the compact set $\overline B$. Together with the gradient
estimate, this proves \eqref{eq:planar-sobolev} and
\eqref{eq:phase-sobolev}.
\end{proof}

\begin{proof}[Proof of Corollary~\ref{cor:uniform-confinement}]
Fix $\delta>0$. For $c\in K_+$, we define
$$
 h_{c,\delta}(z)=\min\{1,\delta^{-1}\dist(z,I_c)\}.
$$
This function vanishes on $I_c$, equals one whenever
$\dist(z,I_c)\ge\delta$, and has Lipschitz constant at most
$\delta^{-1}$. Since $\Lambda_{S,c}=\mathsf{sc}_c$ is supported on
$I_c$ for every $c\in K_+$, we obtain
$$
 \nu_{q_{N,c}}\bigl(\{z:\dist(z,I_c)\ge\delta\}\bigr)
 \le \int_{\mathbb C}h_{c,\delta}\dd(\nu_{q_{N,c}}-\mathsf{sc}_c)
 \le (1+\delta^{-1})\,
     d_{\mathrm{BL}}(\nu_{q_{N,c}},\mathsf{sc}_c).
$$
Taking the supremum over $c\in K_+$ and applying
\eqref{eq:phase-diagram} proves \eqref{eq:uniform-tube-confinement}.

For the logarithmic tail, set $R_+=\max_{c\in K_+}|c|$.
Each measure $\alpha_c$ is supported on $I_c$, hence on
$\{|w|\le2\sqrt{R_+}\}$. If $|z|\ge 4\sqrt{R_+}$, then
$|z-w|\ge |z|/2$ throughout this support. By \eqref{eq:rot-green}, we have
$$
 g_c(z)
 =\int_{\mathbb C}\log|z-w|\dd\alpha_c(w)-\tfrac12\log|c|
 \ge \log|z|-\log(2\sqrt{R_+}).
$$
We may therefore choose $M_0=M_0(K_+)$ so that
$\log(1+|z|)\le 2g_c(z)$ whenever $|z|>M_0$, uniformly in
$c\in K_+$. For every $M\ge M_0$, the nonnegativity of $g_c$
now gives
$$
 \sup_{c\in K_+}\int_{|z|>M}\log(1+|z|)\, d\nu_{q_{N,c}}(z)
 \le 2\sup_{c\in K_+}\int_{\mathbb C}g_c(z)\, d\nu_{q_{N,c}}(z)
 \longrightarrow 0
$$
by \eqref{eq:uniform-green-collapse}. This proves
\eqref{eq:uniform-output-log-tail}.
\end{proof}

\begin{proof}[Proof of Corollary~\ref{cor:outliers}]
Counting zeros with multiplicity gives
$$
 \nu_{p_N}
 =\left(1-\frac{k_N}{N}\right)\nu_{r_N}
  +\frac1N\sum_{j=1}^{k_N}\delta_{\eta_{N,j}}.
$$
Since $k_N/N\to0$ and $\nu_{r_N}\wto\mu_{S,c_0}$, testing against
bounded continuous functions gives $\nu_{p_N}\wto\mu_{S,c_0}$.
Theorem~\ref{thm:main}(i) therefore yields
\eqref{eq:uniform-planar} for arbitrary locations of the added zeros.

Choose $M_0$ so that every zero of every $r_N$ lies in
$\{|z|\le M_0\}$. For each fixed $M\ge M_0$,
$$
\begin{aligned}
 0
 &\le \frac{1}{N}\sum_{j=1}^{k_N}\log(1+|\eta_{N,j}|)
      -\int_{|z|>M}\log(1+|z|)\, d\nu_{p_N}(z)\\
 &=\frac1N\sum_{\substack{1\le j\le k_N\\|\eta_{N,j}|\le M}}
      \log(1+|\eta_{N,j}|)
 \le \frac{k_N}{N}\log(1+M).
\end{aligned}
$$
The right-hand side tends to zero as $N\to\infty$. Thus, for
every fixed $M\ge M_0$, the full sum divided by $N$ and the tail
integral have the same limit superior. Letting $M\to\infty$ in
\eqref{eq:log-tight}, we conclude that $(\nu_{p_N})$ is
logarithmically tight if and only if \eqref{eq:outlier-condition}
holds. Under this condition, Theorem~\ref{thm:main}(ii) gives the
asserted conclusions on every compact parameter set.

Finally, at $c=c_0$ we have $q_{N,c_0}=p_N$. Since $p_N$ is monic,
$N^{-1}\log|p_N|=U_{\nu_{p_N}}$. Proposition~\ref{prop:scalar-defect}
shows that convergence of these potentials to $U_{S,c_0}$ in
$L^1_{loc}(\mathbb C)$ implies logarithmic tightness of
$(\nu_{p_N})_{N\ge 1}$. By the equivalence just proved,
\eqref{eq:outlier-condition} is therefore necessary already at
$c=c_0$.
\end{proof}

\begin{proof}[Proof of Corollary~\ref{cor:iid}]
Since $\mu_{S,c_0}$ is supported on $E_{S,c_0}$, almost surely
$X_j\in E_{S,c_0}$ for every $j\ge1$. Choose a countable dense
subset of $C(E_{S,c_0})$ in the uniform norm. By the strong law
of large numbers, there is an event of probability one on which
$$
 \frac{1}{N}\sum_{j=1}^N f(X_j)
 \longrightarrow \int_{E_{S,c_0}} f\,d\mu_{S,c_0}
$$
for every $f$ in this subset. Uniform approximation extends
the convergence to every $f\in C(E_{S,c_0})$. Thus, on the same
event,
$$
 \nu_{p_N}=\frac{1}{N}\sum_{j=1}^N\delta_{X_j}
 \wto\mu_{S,c_0}.
$$

Fix a realization in this event for which all $X_j$ lie in
$E_{S,c_0}$. The empirical zero measures are supported on this
fixed compact set and are therefore logarithmically tight.
Theorem~\ref{thm:main}(ii) now applies to the resulting
deterministic sequence $(p_N)$. Its conclusions hold uniformly
on every compact parameter set specified in that theorem, all
on the same event of probability one.
\end{proof}

\begin{proof}[Proof of Corollary~\ref{cor:explicit}]
Let $\sigma$ be normalized area measure on $\mathbb D$. For each
$1\le j\le m$, the annulus
$$
 \frac{j-1}{m}\le |u|^2\le\frac{j}{m}
$$
has $\sigma$-mass $1/m$. The arguments of the points
$u_{j,k}^{(m)}$, $1\le k\le m$, are equally spaced. Divide the
annulus into $m$ sectors centered at these arguments. Each sector
has $\sigma$-mass $1/m^2$ and contains its corresponding point
$u_{j,k}^{(m)}$. Its radial width is at most $m^{-1/2}$ and its
outer arc has length at most $2\pi/m$. Thus the largest sector
diameter tends to zero as $m\to\infty$.

By uniform continuity, for every $f\in C(\overline{\mathbb D})$,
$$
 \frac1{m^2}\sum_{j,k=1}^m f(u_{j,k}^{(m)})
 \longrightarrow \int\limits_{\mathbb D}f(u)\,d\sigma(u).
$$
The real-linear map
$$
 u\longmapsto \sqrt S\,u+\frac{c_0}{\sqrt S}\,\overline u
$$
sends $u_{j,k}^{(m)}$ to $\lambda_{j,k}^{(m)}$ and pushes
$\sigma$ forward to $\mu_{S,c_0}$. Consequently,
$\nu_{p_{m^2}}\wto\mu_{S,c_0}$.

All zeros of $p_{m^2}$ lie in the fixed compact ellipse $E_{S,c_0}$,
so the empirical zero measures are logarithmically tight. Both
parts of Theorem~\ref{thm:main} therefore apply along $N=m^2$.
\end{proof}

\section*{Acknowledgments}
The author thanks Brian Hall for helpful suggestions and encouraging discussions. T.V. was partially supported by an AMS--Simons Travel Grant and the UCLA Chancellor's Postdoctoral Fellowship under the UC President's Postdoctoral Fellowship Program.
\bibliographystyle{amsplain}
\bibliography{deterministic_heat_flow}

@misc{Assiotis2026,
  author  = {Assiotis, Theodoros},
  title   = {On the heat flow conjecture for random matrices},
  howpublished = {arXiv:2608.05185},
  year    = {2026},
  url     = {https://arxiv.org/abs/2608.05185}
}

@article{Biane1997,
  author  = {Biane, Philippe},
  title   = {On the free convolution with a semi-circular distribution},
  journal = {Indiana Univ. Math. J.},
  volume  = {46},
  number  = {3},
  pages   = {705--718},
  year    = {1997}
}

@book{Forrester2010,
  author    = {Forrester, Peter J.},
  title     = {Log-Gases and Random Matrices},
  series    = {London Mathematical Society Monographs Series},
  volume    = {34},
  publisher = {Princeton University Press},
  address   = {Princeton, NJ},
  year      = {2010}
}

@article{HallHo2025,
  author  = {Hall, Brian C. and Ho, Ching-Wei},
  title   = {The heat flow conjecture for polynomials and random matrices},
  journal = {Letters in Mathematical Physics},
  volume  = {115},
  number  = {3},
  pages   = {Paper No. 60},
  year    = {2025},
  doi     = {10.1007/s11005-025-01946-9}
}

@article{HHJK2025,
  author  = {Hall, Brian C. and Ho, Ching-Wei and Jalowy, Jonas and Kabluchko, Zakhar},
  title   = {Zeros of random polynomials undergoing the heat flow},
  journal = {Electronic Journal of Probability},
  volume  = {30},
  pages   = {Paper No. 159, 55 pages},
  year    = {2025},
  doi     = {10.1214/25-EJP1421}
}

@article{HofertJalowyKabluchko2026,
  author  = {H{\"o}fert, Antonia and Jalowy, Jonas and Kabluchko, Zakhar},
  title   = {Zeros of polynomial powers under the heat flow},
  journal = {International Mathematics Research Notices},
  volume  = {2026},
  number  = {17},
  pages   = {rnag190},
  year    = {2026},
  doi     = {10.1093/imrn/rnag190}
}

@article{Kabluchko2025,
  author  = {Kabluchko, Zakhar},
  title   = {{Lee--Yang} zeroes of the {Curie--Weiss} ferromagnet, unitary {Hermite} polynomials, and the backward heat flow},
  journal = {Annales Henri Lebesgue},
  volume  = {8},
  pages   = {1--34},
  year    = {2025},
  doi     = {10.5802/ahl.227}
}

@book{SaffTotik2024,
  author    = {Saff, Edward B. and Totik, Vilmos},
  title     = {Logarithmic Potentials with External Fields},
  series    = {Grundlehren der mathematischen Wissenschaften},
  volume    = {316},
  publisher = {Springer},
  address   = {Cham},
  edition   = {Second},
  year      = {2024},
  doi       = {10.1007/978-3-031-65133-5}
}

@book{Szego1975,
  author    = {Szeg{\H{o}}, G{\'a}bor},
  title     = {Orthogonal Polynomials},
  edition   = {Fourth},
  series    = {American Mathematical Society Colloquium Publications},
  volume    = {23},
  publisher = {American Mathematical Society},
  address   = {Providence, RI},
  year      = {1975}
}

@article{VoitWoerner2022,
  author  = {Voit, Michael and Woerner, Jeannette H. C.},
  title   = {Limit theorems for {Bessel} and {Dunkl} processes of large dimensions and free convolutions},
  journal = {Stochastic Processes and their Applications},
  volume  = {143},
  pages   = {207--253},
  year    = {2022},
  doi     = {10.1016/j.spa.2021.10.005}
}

@misc{Jalowy2026,
  author  = {Jalowy, Jonas},
  title   = {Heat flow and repeated differentiation of polynomials with i.i.d.\ roots},
  howpublished = {arXiv:2609.24867},
  year    = {2026},
  url     = {https://arxiv.org/abs/2609.24867}
}

@misc{GalligoNajnudelVu2025,
  author       = {Galligo, Andr{\'e} and Najnudel, Joseph and Vu, Truong},
  title        = {Dynamics of rotationally invariant polynomial root sets under iterated differentiations},
  howpublished = {arXiv:2506.06263},
  year         = {2025},
  url          = {https://arxiv.org/abs/2506.06263}
}

@misc{NajnudelVu2026,
  author       = {Najnudel, Joseph and Vu, Truong},
  title        = {Root dynamics of differentiated polynomials with rotationally invariant structure},
  howpublished = {arXiv:2607.05054},
  year         = {2026},
  url          = {https://arxiv.org/abs/2607.05054}
}

@misc{HallVu2026,
  author       = {Hall, Brian C. and Vu, Truong},
  title        = {Heat flow on polynomials: {A} proof of the heat flow conjecture and universality},
  howpublished = {arXiv:2612.39626},
  year         = {2026},
  url          = {https://arxiv.org/abs/2612.39626}
}

\end{document}